\pdfoutput=1
\documentclass[11pt]{amsart}
\usepackage[margin=1.1in]{geometry}
\usepackage{amsmath,amssymb,amsthm,mathtools}
\usepackage{enumitem}
\usepackage{booktabs,array,longtable}
\usepackage{tikz}
\usepackage[htt]{hyphenat}
\usetikzlibrary{calc}
\usepackage[colorlinks=true,linkcolor=blue!50!black,citecolor=blue!50!black,urlcolor=blue!50!black]{hyperref}

\newtheorem{theorem}{Theorem}[section]
\newtheorem{lemma}[theorem]{Lemma}
\newtheorem{proposition}[theorem]{Proposition}
\newtheorem{corollary}[theorem]{Corollary}

\theoremstyle{definition}
\newtheorem{definition}[theorem]{Definition}
\newtheorem{example}[theorem]{Example}
\theoremstyle{remark}
\newtheorem{remark}[theorem]{Remark}

\newcommand{\N}{\mathbb{N}}
\newcommand{\R}{\mathbb{R}}
\newcommand{\abs}[1]{\lvert #1\rvert}

\newcommand{\col}{\chi}
\newcommand{\Lt}{\mathsf{L}}
\newcommand{\Mt}{\mathsf{M}}
\newcommand{\Rt}{\mathsf{R}}
\newcommand{\lean}[1]{\texttt{\small #1}}
\newcommand{\repo}{\url{https://github.com/daizisheng/erdos-168}}

\title[The limit in Erd\H{o}s Problem 168]{An exact formula for the density of sets without
$\{n,2n,3n\}$}

\author{Jianbo Li}
\author{Shisheng Li}
\author{Xicheng Yang}

\date{7 December 2026}
\subjclass[2020]{Primary 05D05; Secondary 11B75, 68V15}
\keywords{Erd\H{o}s problems, multiplicative patterns, 3-smooth numbers, hitting sets, formal verification, Lean}

\begin{document}

\begin{abstract}
Let $F(N)$ be the largest size of a subset of $\{1,\dots,N\}$ containing no triple
$\{n,2n,3n\}$. Graham, Spencer and Witsenhausen showed in 1977 that $F(N)/N$ converges to a
limit $\rho$, given by a series over the $3$-smooth numbers whose terms involve $\tau(t)$, the
least number of points meeting every \emph{corner} $\{(a,b),(a+1,b),(a,b+1)\}$ of the
staircase $\{(a,b)\in\N^2: 2^a3^b\le t\}$. Chung, Erd\H{o}s and Graham proposed a three-colour
formula for $\tau(t)$ and asked whether it always holds; it fails first at $t=1536$. We prove
a corrected formula: for every real $t\ge0$,
\[
  \tau(t)=\min_{c\in\{0,1,2\}}\bigl(N_c(t)-\gamma_c(t)\bigr),
\]
where $N_c(t)$ is the number of points with $a+2b\equiv c\pmod 3$ and
$\gamma_c(t)\in\{0,1\}$ is a correction determined by the first four row lengths of the
staircase. Consequently the limit in the first part of Erd\H{o}s Problem~168 is given by an
explicit series, $\rho=0.80096575500655898909\ldots$. Geometrically, some minimum cover is a colour class modified by at most one of two local
changes at the right boundary. The proof is an induction on $t$; its main new ingredient is an
elementary packing of disjoint corners that bounds covers containing a full colour class of the
bottom row. The results, including the finite base of the induction, are formalized in Lean~4
with Mathlib. The irrationality of $\rho$, asked in the second part of
the problem, remains open.
\end{abstract}

\maketitle

\section{Introduction}\label{sec:intro}

For a positive integer $N$ let $F(N)$ denote the maximum cardinality of a set
$A\subseteq\{1,\dots,N\}$ that contains no triple of the form $\{n,2n,3n\}$. Erd\H{o}s
asked for the value of $\lim_{N\to\infty}F(N)/N$, and whether this limit is irrational; this
is Problem~168 in Bloom's list \cite{EP168}.

Graham, Spencer and Witsenhausen \cite{GSW} proved that the limit exists, in a general
framework for sets avoiding the solutions of linear forms. For the triple $\{n,2n,3n\}$
their argument \cite[p.~107]{GSW} runs as follows. Every positive integer can be written
uniquely as $2^a3^br$ with $\gcd(r,6)=1$, and the forbidden triples only connect integers
with the same $r$, so the problem splits into independent blocks, each involving only the
$3$-smooth numbers $2^a3^b$. Following the geometric picture of Chung, Erd\H{o}s and
Graham \cite[p.~7]{CEG}, we identify $2^a3^b$ with the lattice point $(a,b)$, where
$\N=\{0,1,2,\dots\}$. For fixed $r$
the integers $2^a3^br\le N$ then correspond to the points of the staircase
\[
  D_t=\{(a,b)\in\N^2:\ 2^a3^b\le t\},\qquad t=N/r,
\]
and a triple $\{n,2n,3n\}$ corresponds to a \emph{corner}
$K(a,b)=\{(a,b),(a+1,b),(a,b+1)\}$ contained in $D_t$ (an ``L'' in the terminology
of~\cite{CEG}). Thus the complement of a triple-free set must meet every corner of every
staircase $D_{N/r}$, and the problem splits into independent copies of the finite problem
\[
  \tau(t)=\min\{\abs{Y}:\ Y\subseteq D_t \text{ meets every corner contained in } D_t\}.
\]
One obtains (Section~\ref{sec:reduction})
\begin{equation}\label{eq:gsw}
  \lim_{N\to\infty}\frac{F(N)}{N}
  =\rho:=1-\frac13\sum_{v\ \text{3-smooth}}\frac{\tau(v)-\tau(v-1)}{v},
\end{equation}
where $v$ runs over the integers $2^a3^b$. Each increment $\tau(v)-\tau(v-1)$ is $0$ or
$1$ and the series converges rapidly, so~\eqref{eq:gsw} makes $\rho$ computable. It does
not make $\rho$ explicit: $\tau(t)$ is the optimum of a hitting-set problem on a board with
about $\frac12\log_2 t\log_3 t$ points. Graham, Spencer and Witsenhausen remarked that there
does not seem to be any simple way to determine these numbers \cite[p.~108]{GSW}. They
suggested that the largest triple-free subset of the first $k$ $3$-smooth numbers might
have $1+\lfloor 2k/3\rfloor$ elements when $k\not\equiv0\pmod 3$, and that optimal sets
might always have a simple structure modulo~$3$ (ibid.).

Chung, Erd\H{o}s and Graham \cite{CEG} returned to the problem in 2002. They colour the
point $(a,b)$ by $a-b\equiv a+2b\pmod 3$ \cite[pp.~7--8]{CEG}. Every corner contains
exactly one point of each colour, so every colour class is a cover, and a point that lies in
no corner can be removed from its class. This gives an upper bound for $\tau$. They observed
that it appeared to be exact, but could not prove it, and asked whether it always holds and
whether there is an efficient way to determine $\tau$ for large arguments
\cite[p.~13]{CEG}. In our notation, the formula says that $\tau(t)$ is the minimum over the
three colours of the size of the colour class, after removing the endpoint of the bottom row
if it lies in no corner. Boris Alexeev found that this fails first at $t=1536$, the $45$th
$3$-smooth number, where the conjectured value is $15$ and $\tau(1536)=14$ \cite{EP168}.
The numerical lower bound for the density of hitting sets stated in \cite{CEG} is not
correct; see the end of Section~\ref{sec:main}.

\subsection{Main results}
\begin{figure}[t]
\centering
\begin{tikzpicture}[scale=0.62]
  \node[circle,draw,inner sep=1.6pt,font=\scriptsize] at (0,0) {0};
  \node[circle,draw,inner sep=1.6pt,font=\scriptsize] at (1,0) {1};
  \node[circle,draw,fill=gray!25,inner sep=1.6pt,font=\scriptsize] at (2,0) {2};
  \node[circle,draw,inner sep=1.6pt,font=\scriptsize] at (3,0) {0};
  \node[circle,draw,inner sep=1.6pt,font=\scriptsize] at (4,0) {1};
  \node[circle,draw,fill=gray!25,inner sep=1.6pt,font=\scriptsize] at (5,0) {2};
  \node[circle,draw,inner sep=1.6pt,font=\scriptsize] at (6,0) {0};
  \node[circle,draw,inner sep=1.6pt,font=\scriptsize] at (7,0) {1};
  \node[circle,draw,fill=gray!25,inner sep=1.6pt,font=\scriptsize] at (8,0) {2};
  \node[circle,draw,inner sep=1.6pt,font=\scriptsize] at (9,0) {0};
  \node[circle,draw,inner sep=1.6pt,font=\scriptsize] at (10,0) {1};
  \node[circle,draw,fill=gray!25,inner sep=1.6pt,font=\scriptsize] at (0,1) {2};
  \node[circle,draw,inner sep=1.6pt,font=\scriptsize] at (1,1) {0};
  \node[circle,draw,inner sep=1.6pt,font=\scriptsize] at (2,1) {1};
  \node[circle,draw,fill=gray!25,inner sep=1.6pt,font=\scriptsize] at (3,1) {2};
  \node[circle,draw,inner sep=1.6pt,font=\scriptsize] at (4,1) {0};
  \node[circle,draw,inner sep=1.6pt,font=\scriptsize] at (5,1) {1};
  \node[circle,draw,fill=gray!25,inner sep=1.6pt,font=\scriptsize] at (6,1) {2};
  \node[circle,draw,inner sep=1.6pt,font=\scriptsize] at (7,1) {0};
  \node[circle,draw,inner sep=1.6pt,font=\scriptsize] at (8,1) {1};
  \node[circle,draw,fill=gray!25,inner sep=1.6pt,font=\scriptsize] at (9,1) {2};
  \node[circle,draw,inner sep=1.6pt,font=\scriptsize] at (0,2) {1};
  \node[circle,draw,fill=gray!25,inner sep=1.6pt,font=\scriptsize] at (1,2) {2};
  \node[circle,draw,inner sep=1.6pt,font=\scriptsize] at (2,2) {0};
  \node[circle,draw,inner sep=1.6pt,font=\scriptsize] at (3,2) {1};
  \node[circle,draw,fill=gray!25,inner sep=1.6pt,font=\scriptsize] at (4,2) {2};
  \node[circle,draw,inner sep=1.6pt,font=\scriptsize] at (5,2) {0};
  \node[circle,draw,inner sep=1.6pt,font=\scriptsize] at (6,2) {1};
  \node[circle,draw,fill=gray!25,inner sep=1.6pt,font=\scriptsize] at (7,2) {2};
  \node[circle,draw,inner sep=1.6pt,font=\scriptsize] at (0,3) {0};
  \node[circle,draw,inner sep=1.6pt,font=\scriptsize] at (1,3) {1};
  \node[circle,draw,fill=gray!25,inner sep=1.6pt,font=\scriptsize] at (2,3) {2};
  \node[circle,draw,inner sep=1.6pt,font=\scriptsize] at (3,3) {0};
  \node[circle,draw,inner sep=1.6pt,font=\scriptsize] at (4,3) {1};
  \node[circle,draw,fill=gray!25,inner sep=1.6pt,font=\scriptsize] at (5,3) {2};
  \node[circle,draw,fill=gray!25,inner sep=1.6pt,font=\scriptsize] at (0,4) {2};
  \node[circle,draw,inner sep=1.6pt,font=\scriptsize] at (1,4) {0};
  \node[circle,draw,inner sep=1.6pt,font=\scriptsize] at (2,4) {1};
  \node[circle,draw,fill=gray!25,inner sep=1.6pt,font=\scriptsize] at (3,4) {2};
  \node[circle,draw,inner sep=1.6pt,font=\scriptsize] at (4,4) {0};
  \node[circle,draw,inner sep=1.6pt,font=\scriptsize] at (0,5) {1};
  \node[circle,draw,fill=gray!25,inner sep=1.6pt,font=\scriptsize] at (1,5) {2};
  \node[circle,draw,inner sep=1.6pt,font=\scriptsize] at (2,5) {0};
  \node[circle,draw,inner sep=1.6pt,font=\scriptsize] at (0,6) {0};
  \node[circle,draw,inner sep=1.6pt,font=\scriptsize] at (1,6) {1};
  \draw[very thick,red] (7.65,-0.35)--(8.35,0.35); \draw[very thick,red] (7.65,0.35)--(8.35,-0.35);
  \draw[very thick,red] (8.65,0.65)--(9.35,1.35); \draw[very thick,red] (8.65,1.35)--(9.35,0.65);
  \draw[very thick,red] (6.65,1.65)--(7.35,2.35); \draw[very thick,red] (6.65,2.35)--(7.35,1.65);
  \draw[very thick,blue] (8.62,-0.38) rectangle (9.38,0.38);
  \draw[very thick,blue] (6.62,0.62) rectangle (7.38,1.38);
  \node[anchor=west,font=\small] at (11.3,0) {$b=0$};
  \node[anchor=west,font=\small] at (11.3,6) {$b=6$};
\end{tikzpicture}
\caption{The staircase $D_{1536}$; each point carries its colour $a+2b\bmod 3$. Each colour
class has $15$ points, and the colour class $2$ (shaded) is a cover. Removing the three
crossed points at the right end of the first three rows and adding the two boxed points gives a
cover with $14$ points (the three-for-two exchange, Lemma~\ref{lem:upper}(c) with $m=8$);
$\tau(1536)=14$.}
\label{fig:1536}
\end{figure}
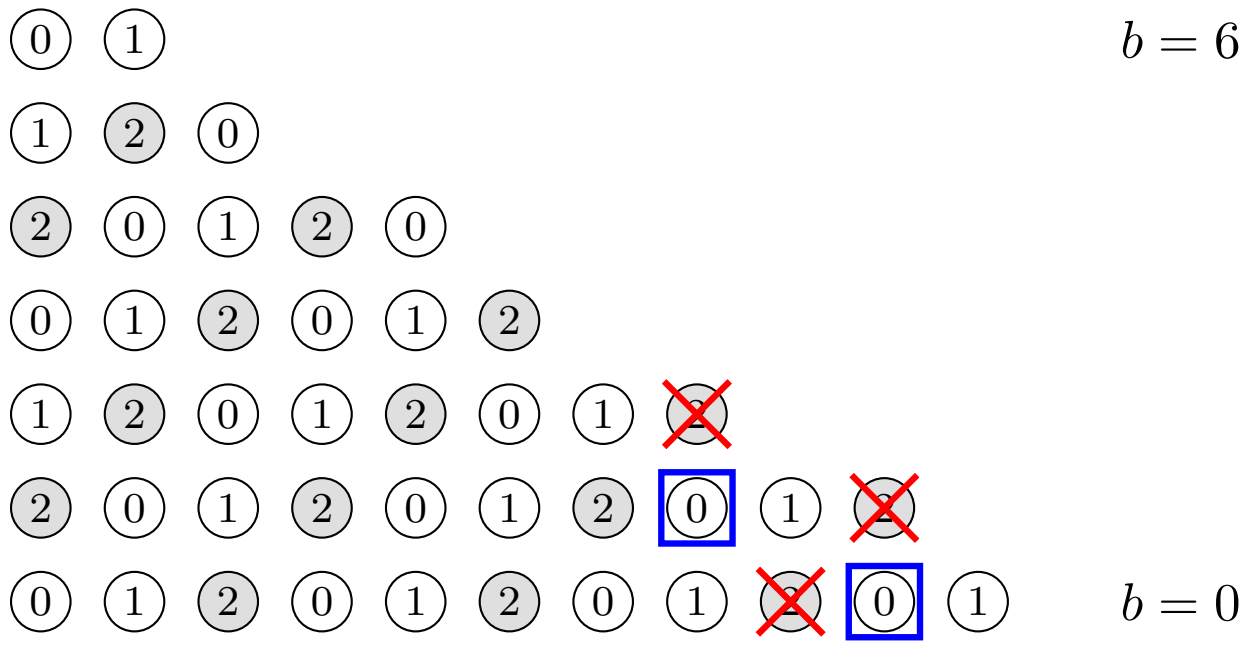

We first state the result geometrically. The upper bound of Chung, Erd\H{o}s and Graham comes
from two facts: each colour class is a cover, and the endpoint of the bottom row can be
deleted from its colour class if it lies in no corner. There is a second local improvement:
when the right ends of the first three rows have a certain shape, three points of a colour
class there can be replaced by two (Figure~\ref{fig:1536}). We prove that these two changes
suffice:
\begin{quote}
every staircase has a minimum cover that is a colour class, or is obtained from a colour class
by one of these two local changes at the right boundary.
\end{quote}
We determine the optimum; we do not classify all minimum covers.

The precise statement is as follows. For $t\ge0$ and $b\ge0$ let $\ell_b=\ell_b(t)$ be the
number of points of $D_t$ in row $b$, i.e.\ the number of $a\ge0$ with $2^a3^b\le t$ (so
$\ell_b=0$ for an empty row), and put $d_b=\ell_b-\ell_{b+1}$. For $c\in\{0,1,2\}$ let
$N_c(t)$ be the number of $(a,b)\in D_t$ with $a+2b\equiv c\pmod 3$. Define the correction
$\gamma_c(t)\in\{0,1\}$ by
\begin{equation}\label{eq:gamma}
\gamma_c(t)=
\begin{cases}
1 & \text{if } d_0=2 \text{ and } c\equiv \ell_0-1 \pmod 3,\\
1 & \text{if } (d_0,d_1,d_2)=(1,2,2) \text{ and } c\equiv \ell_0 \pmod 3,\\
0 & \text{otherwise,}
\end{cases}
\end{equation}
and put
\begin{equation}\label{eq:g}
  g(t)=\min_{c\in\{0,1,2\}}\bigl(N_c(t)-\gamma_c(t)\bigr).
\end{equation}
For $t\ge2$ the first line of~\eqref{eq:gamma} corresponds to deleting the cornerless endpoint
of the bottom row ($D_1$ is a single point, and there the correction would not change the
minimum), which is the correction of Chung, Erd\H{o}s and Graham; the second corresponds to
the three-for-two exchange and is new (Lemma~\ref{lem:upper}).

\begin{theorem}\label{thm:G1}
For every real number $t\ge0$ we have $\tau(t)=g(t)$.
\end{theorem}

Computing $g$ only requires counting residue classes row by row and looking at the shape of
the first four rows. The points of colour $c$ in row $b$ are the $(a,b)$ with
$a\equiv c-2b\pmod 3$; if $r_c(b)\in\{0,1,2\}$ is the residue of $c-2b$ modulo $3$, then
\[
  N_c(t)=\sum_{b\ge0}\left\lfloor\frac{\ell_b(t)+2-r_c(b)}{3}\right\rfloor,\qquad
  \ell_b(t)=\lfloor\log_2t-b\log_23\rfloor+1\quad(3^b\le t).
\]
For example, for $t=1536$ the row lengths are $(11,10,8,6,5,3,2)$, each colour has $15$
points, and $d_0=1$, so the formula of Chung, Erd\H{o}s and Graham gives $15$; since
$(d_0,d_1,d_2)=(1,2,2)$, the second correction lowers the candidate of colour $2$ to $14$,
which is $\tau(1536)$.

Theorem~\ref{thm:G1} answers the question of \cite{CEG}. It also refutes the guess of
\cite{GSW} mentioned above. Writing $v_k$ for the $k$th $3$-smooth number, that guess says
$\tau(v_k)=k-1-\lfloor2k/3\rfloor$ for $k\not\equiv0\pmod3$. It holds for $k\le42$ and
fails first at $k=43$, where $v_{43}=1296$ and $\tau(1296)=13$ while the guess gives $14$.

Substituting Theorem~\ref{thm:G1} into~\eqref{eq:gsw} replaces the finite optimization
problems in the series by an explicit formula, and gives an explicit convergent series for
the limit.

\begin{theorem}\label{thm:limit}
\[
  \lim_{N\to\infty}\frac{F(N)}{N}
  =1-\frac13\sum_{a,b\ge0}\frac{g(2^a3^b)-g(2^a3^b-1)}{2^a3^b}.
\]
\end{theorem}

Each term of the series is computed from the row lengths of $D_v$ and $D_{v-1}$, $v=2^a3^b$.
Summing the series in exact rational arithmetic with an explicit bound for the tail
(Section~\ref{sec:main}) gives
\[
  \rho=0.80096575500655898909042032638808241322\ldots,
\]
and further digits can be computed in the same way. The first $35$ digits agree with the
value computed by Eberhard from~\eqref{eq:gsw} and recorded in the OEIS~\cite{OEIS}.

\medskip\noindent\textbf{Formalization.}
A Lean~4 \cite{Lean} formalization with Mathlib \cite{Mathlib} proves
Theorems~\ref{thm:G1} and~\ref{thm:limit}. The final theorem \lean{Erdos168.erdos168\_part\_i}
is stated for the function $F$ copied verbatim from the formal-conjectures project \cite{FC},
has no hypotheses, and depends only on the axioms \lean{propext}, \lean{Classical.choice} and
\lean{Quot.sound}. The finite base is checked by kernel reduction from explicit certificates;
beyond the Lean kernel, the toolchain and Mathlib, no compiled checker and no external solver
is trusted. The formalization follows the proofs of
this paper, statement by statement (Section~\ref{sec:lean}). The source code is available
at \repo\ (release \lean{v1.0}). The numerical value of $\rho$ is not part of the formalization.

We do not address the second question of Problem~168: we do not know whether $\rho$ is
irrational.

\subsection{Related work}
Veselinov \cite{Veselinov} recently studied extremal densities for forbidden configurations
in $S$-smooth numbers. For the present problem his results give
$\tau(v_k)=\frac13k+O(\sqrt k)$ and $F(N)=\rho N+O(\log^2N)$; the latter rate also follows
directly from Lemma~\ref{lem:decomp} below. Elementary bounds and numerical computations of
$\rho$ are discussed on the problem page and its forum thread~\cite{EP168}.

\subsection{Outline of the proof}\label{sec:overview}
The upper bound $\tau\le g$ is the construction described above (Section~\ref{sec:board}). The
work is in the lower bound, which is proved by strong induction on the integer
$n=\lfloor t\rfloor$ (the staircase depends only on $\lfloor t\rfloor$). The cases
$n\le55296$ are verified by a certified computation (Section~\ref{sec:base}). Let $n>55296$
and suppose that $D_n$ has a \emph{failure} $Y$, a cover with $\abs{Y}\le g(n)-1$.

\emph{Removing three rows.} The part of $Y$ in rows $3$ and higher is, after translation, a
cover of the smaller staircase $D_{n_{0,3}}$ ($n_{0,3}=\lfloor n/27\rfloor$), so it has at
least $g(n_{0,3})$ points by induction. The first three rows form a \emph{strip} of width
three, and every cover has at least $m+1$ points there, where $m=\ell_2$
(Section~\ref{sec:strips}). On the other hand, counting points gives
$g(n)\le g(n_{0,3})+m+2$. Hence
\[
  g(n)-1\ \ge\ \abs{Y}\ \ge\ g(n_{0,3})+(m+1)\ \ge\ g(n)-1 ,
\]
and equality holds throughout. For two of the four possible shapes of the first rows (the
\emph{heads} $121$ and $221$, Corollary~\ref{cor:heads}) one finds one more point, and this
is already a contradiction.

\emph{Rigidity at equality.} A strip carrying the minimum number of points is described by a
\emph{word} in the letters $\Lt,\Mt,\Rt$, which records column by column which of the three
rows the cover uses; only five pairs of adjacent letters are possible
(Figure~\ref{fig:grammar}). The word determines the number of points of $Y$ in each row, and
it forces points of $Y$ in row $3$: one for each letter $\Mt$, up to boundary terms
(Figure~\ref{fig:strip}).

\emph{Budgets.} Removing the first row, the first two rows or the first four rows and using
the induction hypothesis bounds the number of points of $Y$ in these rows. These budgets are
tight enough to force the word to be nearly periodic, of period $\Rt\Lt\Mt$; then the letters
$\Mt$ force a whole colour class of row $3$ into $Y$.

\emph{Contradiction.} Row $3$ is the bottom row of $D_{n_{0,3}}$, where $Y$ has only
$g(n_{0,3})$ points, fewer than the colour class. This contradicts the following elementary
inequality (Lemma~\ref{lem:bottom}), which is proved by exhibiting disjoint corners
(Figure~\ref{fig:restrict}):
\begin{quote}
a cover of $D_n$ that contains every point of colour $c$ in the bottom row has at least
$N_c(n)$ points.
\end{quote}
In head $122$ the word is periodic only up to one inserted letter $\Mt$, which shifts the
phase of the forced points. When this letter is at an end of the word the argument above
applies; when it is inside, a budget for row $3$ obtained from two further cuts (removing the
first column together with the first row, Figure~\ref{fig:cuts}, or with the first four rows) leaves a corner of $D_n$ that $Y$
does not meet. Figure~\ref{fig:plan} at the beginning of Section~\ref{sec:lower} shows the
complete structure.

\section{The reduction of Graham, Spencer and Witsenhausen}\label{sec:reduction}

We write $\N=\{0,1,2,\dots\}$. A \emph{point} is an element $p=(a,b)\in\N^2$, and its
\emph{weight} is $\mathrm{wt}(p)=2^a3^b$. The weight map is injective. For real $t$ let
$D_t=\{p:\ \mathrm{wt}(p)\le t\}$. Since weights are integers, $D_t=D_{\lfloor t\rfloor}$, and as a
function of $t$ the staircase $D_t$ only changes at the $3$-smooth numbers $v=2^a3^b$,
where exactly one point (of weight $v$) is added.

The \emph{corner} at $(a,b)$ is $K(a,b)=\{(a,b),(a+1,b),(a,b+1)\}$. Its weights are
$x,2x,3x$ with $x=2^a3^b$. We say that $K(a,b)$ is a corner of a set $D\subseteq\N^2$ if
$K(a,b)\subseteq D$; for a staircase this just means $(a+1,b),(a,b+1)\in D$. A
\emph{cover} of $D$ is a set $Y\subseteq D$ meeting every corner of $D$, and
\[
  \tau(t)=\min\{\abs{Y}: Y\text{ a cover of }D_t\}.
\]

\begin{lemma}\label{lem:tau-basic}
$\tau$ is non-decreasing, $\tau(t)=0$ for $t<3$, and for every integer $v\ge1$ we have
$\tau(v)-\tau(v-1)\in\{0,1\}$, with $\tau(v)=\tau(v-1)$ unless $v$ is $3$-smooth.
\end{lemma}

\begin{proof}
If $t\le t'$ then $D_t\subseteq D_{t'}$, every corner of $D_t$ is a corner of $D_{t'}$,
and $Y\cap D_t$ is a cover of $D_t$ whenever $Y$ is a cover of $D_{t'}$. This gives
monotonicity. If $v$ is not $3$-smooth then $D_v=D_{v-1}$. If $v=\mathrm{wt}(p)$, then
$D_v=D_{v-1}\cup\{p\}$, and adding $p$ to a cover of $D_{v-1}$ gives a cover of $D_v$,
since every new corner contains $p$. For $t<3$ the staircase has no corner.
\end{proof}

That the increments are at most $1$ is observed in \cite[p.~107]{GSW} (in terms of largest
triple-free sets); see also \cite[p.~11]{CEG} and \cite[Corollary~1.2 and
Proposition~6.3]{Veselinov}.

\begin{lemma}[Decomposition]\label{lem:decomp}
For every $N\ge1$,
\[
  N-F(N)=\sum_{\substack{1\le r\le N\\ \gcd(r,6)=1}}\tau\bigl(\lfloor N/r\rfloor\bigr).
\]
\end{lemma}

\begin{proof}
For $r$ coprime to $6$ let $C_r=\{2^a3^br\le N\}$; these sets partition
$\{1,\dots,N\}$, and $(a,b)\mapsto 2^a3^br$ is a bijection from $D_{N/r}$ onto $C_r$.
A triple $\{n,2n,3n\}\subseteq\{1,\dots,N\}$ lies in a single class $C_r$, and is the
image of a corner of $D_{N/r}$; conversely every such corner gives a triple. Hence
$A\subseteq\{1,\dots,N\}$ is triple-free if and only if, for every $r$, the preimage of
$C_r\setminus A$ is a cover of $D_{N/r}$. Minimizing the complement class by class gives
the formula.
\end{proof}

The decomposition is from \cite[p.~107]{GSW}; for a general finite set of primes the
identity is stated explicitly in \cite[Proposition~4.1]{Veselinov}.

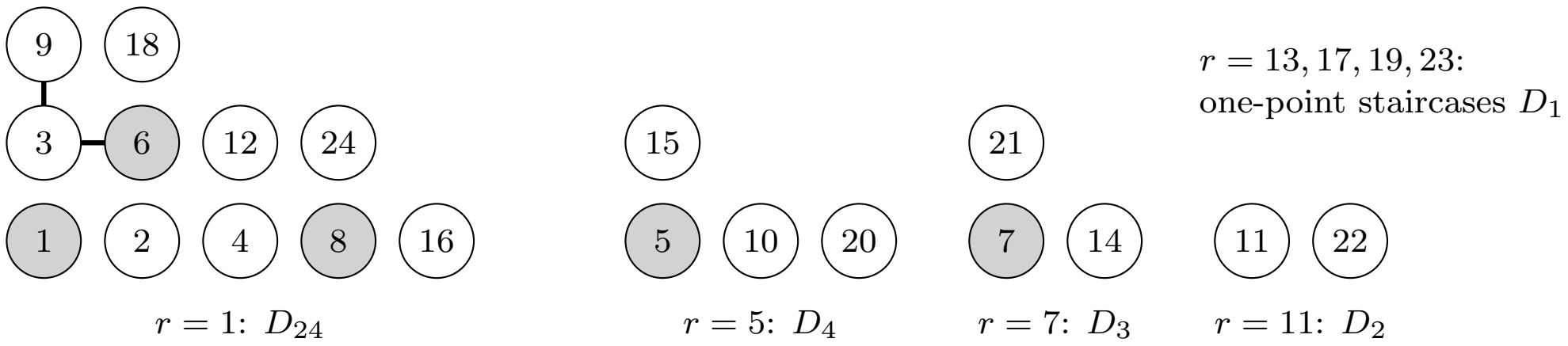
\begin{figure}[t]
\centering
\begin{tikzpicture}[scale=0.82,every node/.style={font=\scriptsize}]
  \tikzset{pt/.style={circle,draw,minimum size=6.2mm,inner sep=0pt},
           hit/.style={pt,fill=gray!35}}
  \draw[very thick] (0,1)--(1,1); \draw[very thick] (0,1)--(0,2);
  \foreach \a/\b/\v in {1/0/2,2/0/4,4/0/16,0/1/3,2/1/12,3/1/24,0/2/9,1/2/18}{\node[pt,fill=white] at (\a,\b) {$\v$};}
  \foreach \a/\b/\v in {0/0/1,3/0/8,1/1/6}{\node[hit] at (\a,\b) {$\v$};}
  \node at (2,-0.85) {$r=1$: $D_{24}$};
  \begin{scope}[xshift=6.3cm]
  \node[hit] at (0,0) {$5$}; \node[pt] at (1,0) {$10$}; \node[pt] at (2,0) {$20$}; \node[pt] at (0,1) {$15$};
  \node at (1,-0.85) {$r=5$: $D_4$};
  \end{scope}
  \begin{scope}[xshift=9.8cm]
  \node[hit] at (0,0) {$7$}; \node[pt] at (1,0) {$14$}; \node[pt] at (0,1) {$21$};
  \node at (0.5,-0.85) {$r=7$: $D_3$};
  \end{scope}
  \begin{scope}[xshift=12.3cm]
  \node[pt] at (0,0) {$11$}; \node[pt] at (1,0) {$22$};
  \node at (0.5,-0.85) {$r=11$: $D_2$};
  \end{scope}
  \node[anchor=west,align=left] at (11.6,1.6) {$r=13,17,19,23$:\\ one-point staircases $D_1$};
\end{tikzpicture}
\caption{The decomposition of $\{1,\dots,24\}$. Each $r\le24$ coprime to $6$ gives a staircase
$D_{\lfloor24/r\rfloor}$; the point $(a,b)$ is labelled by the integer $2^a3^br$. The triple
$\{3,6,9\}$ is the corner $K(0,1)$ (thick lines). The $5$ shaded points form a minimum cover
of each staircase; removing them gives $F(24)=19$ (Example~\ref{ex:N24}).}
\label{fig:decomp}
\end{figure}

\begin{example}\label{ex:N24}
Let $N=24$ (Figure~\ref{fig:decomp}). The integers $r\le24$ coprime to $6$ are
$1,5,7,11,13,17,19,23$, and the corresponding staircases are $D_{24}$, $D_4$, $D_3$, $D_2$
and four copies of $D_1$. The staircase $D_{24}$ has the three rows $\{1,2,4,8,16\}$,
$\{3,6,12,24\}$, $\{9,18\}$ and six corners, corresponding to the triples $\{1,2,3\}$,
$\{2,4,6\}$, $\{3,6,9\}$, $\{4,8,12\}$, $\{6,12,18\}$, $\{8,16,24\}$; the triples
$\{5,10,15\}$ and $\{7,14,21\}$ are the only corners of $D_4$ and $D_3$, and $D_2$, $D_1$
have no corner. The corners $\{1,2,3\}$, $\{6,12,18\}$, $\{8,16,24\}$ of $D_{24}$ are pairwise
disjoint, and $\{1,6,8\}$ meets all six corners; so $\tau(24)=3$. Hence $\tau(4)=\tau(3)=1$,
$\tau(2)=\tau(1)=0$, $24-F(24)=5$ and $F(24)=19$; removing $\{1,6,8\}\cup\{5\}\cup\{7\}$
leaves a triple-free set with $19$ elements.
\end{example}

\begin{proposition}\label{prop:gsw}
$F(N)/N\to\rho$, where $\rho$ is given by~\eqref{eq:gsw}.
\end{proposition}

\begin{proof}
Write $\delta(v)=\tau(v)-\tau(v-1)\in\{0,1\}$, which vanishes unless $v$ is $3$-smooth.
Since $\tau(0)=0$ we have $\tau(m)=\sum_{v\le m}\delta(v)$. Let $\Phi(x)$ be the number
of integers $1\le r\le x$ coprime to $6$. By Lemma~\ref{lem:decomp},
\[
  \frac{N-F(N)}{N}=\sum_{r}\sum_{v\le N/r}\frac{\delta(v)}{N}
  =\sum_{v\ \text{3-smooth}}\delta(v)\,\frac{\Phi(N/v)}{N}.
\]
Since exactly two of any six consecutive integers are coprime to $6$, $\Phi(x)=x/3+O(1)$;
so for fixed $v$, $\Phi(N/v)/N\to1/(3v)$, and $0\le\delta(v)\Phi(N/v)/N\le 1/v$. Since
$\sum_{v\ \text{3-smooth}}1/v=\bigl(\sum_a2^{-a}\bigr)\bigl(\sum_b3^{-b}\bigr)=3$, dominated
convergence gives $(N-F(N))/N\to\frac13\sum_v\delta(v)/v$.
\end{proof}

Proposition~\ref{prop:gsw} is due to Graham, Spencer and Witsenhausen
\cite[(11), (12)]{GSW}; Veselinov \cite[Corollary~1.2]{Veselinov} rederived it in the same
form, with error term $O(\log^2N)$. The
remainder of the paper determines $\tau$.

\section{The staircase, the colouring, and the upper bound}\label{sec:board}

\subsection{Rows and columns}
Since $D_t=D_{\lfloor t\rfloor}$ we work with integer cutoffs $n\ge1$. The \emph{rows} of
$D_n$ are the sets $\{(a,b)\in D_n\}$ with $b$ fixed, the \emph{columns} those with $a$
fixed. Let
\[
  \ell_b=\ell_b(n)=\#\{a:\ 2^a3^b\le n\},\qquad h_a=h_a(n)=\#\{b:\ 2^a3^b\le n\}
\]
be the row lengths and column heights, so that $(a,b)\in D_n$ if and only if $a<\ell_b$,
if and only if $b<h_a$. The rows are non-increasing in $b$, and we write
$d_b=\ell_b-\ell_{b+1}$ for the \emph{drops}.

\begin{lemma}\label{lem:gaps}
Let $\theta=\log_23$ and $j\ge1$.
\begin{enumerate}[label=(\alph*)]
\item If row $b+j$ is non-empty, then
$\ell_b-\ell_{b+j}\in\{\lfloor j\theta\rfloor,\lfloor j\theta\rfloor+1\}$.
\item If column $a+j$ is non-empty, then
$h_a-h_{a+j}\in\{\lfloor j/\theta\rfloor,\lfloor j/\theta\rfloor+1\}$.
\end{enumerate}
\end{lemma}

\begin{proof}
Row $b$ is non-empty if and only if $3^b\le n$, and then $\ell_b=\lfloor x-b\theta\rfloor+1$
with $x=\log_2n$. For real $y,z$ we have
$\lfloor y\rfloor-\lfloor y-z\rfloor\in\{\lfloor z\rfloor,\lfloor z\rfloor+1\}$; taking
$y=x-b\theta$ and $z=j\theta$ gives (a). Similarly
$h_a=\lfloor\log_3n-a/\theta\rfloor+1$ when column $a$ is non-empty, which gives (b).
\end{proof}

Since $\ell_b-\ell_{b+j}$ is the sum of $j$ consecutive drops, and
$\lfloor j\theta\rfloor=1,3,4,6,7$ for $j=1,\dots,5$ (as $3^j$ lies between $2^1,2^2$;
$2^3,2^4$; $2^4,2^5$; $2^6,2^7$; $2^7,2^8$), Lemma~\ref{lem:gaps}(a) shows that, as long as the rows involved are non-empty, every drop is $1$ or
$2$, and $j$ consecutive drops sum to $3$ or $4$ ($j=2$), $4$ or $5$ ($j=3$), $6$ or $7$
($j=4$), $7$ or $8$ ($j=5$). In particular there are no two consecutive drops equal
to~$1$ and no three consecutive drops equal to~$2$.

\begin{corollary}[Heads]\label{cor:heads}
If $n\ge256$ then $(d_0,d_1,d_2)$ is one of $(1,2,1)$, $(1,2,2)$, $(2,1,2)$, $(2,2,1)$. We call
this triple the \emph{head} of $D_n$ and write it as $121$, $122$, $212$ or $221$.
\end{corollary}

\begin{figure}[t]
\centering
\begin{tikzpicture}[scale=0.42]
\foreach \panel/\name/\la/\lb/\lc/\ld in {0/121/6/5/3/2, 1/122/6/5/3/1, 2/212/6/4/3/1, 3/221/7/5/3/2}{
  \begin{scope}[xshift=\panel*9.2cm]
  \foreach \b/\len in {0/\la,1/\lb,2/\lc,3/\ld}{
    \foreach \x in {1,...,\len}{\pgfmathtruncatemacro{\xx}{\x-1}\fill (\xx,\b) circle (0.17);}
    \node[font=\tiny] at (-0.9,\b) {$\cdots$};}
  \draw[gray] (3,-0.45)--(3,-0.65); \node[font=\tiny,anchor=north] at (3,-0.6) {$m$};
  \node[font=\scriptsize] at (3,-1.7) {head \name};
  \end{scope}}
\end{tikzpicture}
\caption{The four heads: the right ends of rows $0,1,2,3$ (from bottom to top) of $D_n$,
showing only the columns from $m-3$ on, where $m=\ell_2$. Rows $0,1,2$ are longer than the
row above by $d_0,d_1,d_2$ points; for example, head $221$ has row lengths
$(m+4,m+2,m,m-1)$.}
\label{fig:heads}
\end{figure}
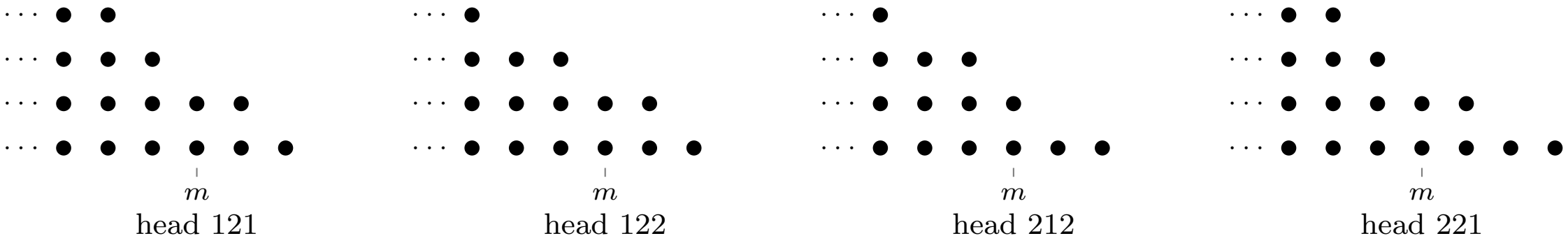

Applying (b) with $j=1,2$ ($\lfloor1/\theta\rfloor=0$, $\lfloor2/\theta\rfloor=1$) shows that the first three columns have heights
\begin{equation}\label{eq:vshapes}
  (h_0,h_1,h_2)\in\{(k+1,k,k-1),\ (k+1,k,k),\ (k+1,k+1,k)\}
\end{equation}
for some $k$; we call these the
\emph{vertical types} A, B and~C.

For larger $n$ more drops are determined by the head. We shall use the following facts
for $n\ge6912$. (They only need rows $0,\dots,7$ to be non-empty, i.e.\ $3^7\le n$; the
bound $6912$ is the one used in the formalization and is not sharp.)
\begin{equation}\label{eq:tails}
\begin{aligned}
  &\text{head } 122 \implies (d_3,d_4,d_5)=(1,2,1);\qquad
  \text{head } 121 \text{ or } 221 \implies d_3=2;\\
  &\text{head } 212 \implies (d_3,d_4)=(1,2)\ \text{or}\ (d_3,d_4,d_5,d_6)=(2,1,2,1).
\end{aligned}
\end{equation}
For example, in head $122$ we have $d_1+d_2=4$, so $d_1+d_2+d_3\le5$ gives $d_3=1$;
then $d_3+d_4\ge3$ gives $d_4=2$, and $d_1+\dots+d_5\le8$ gives $d_5=1$. In head $212$,
if $d_3=1$ then $d_4=2$; if $d_3=2$ then $d_2+d_3+d_4\le5$, $d_4+d_5\ge3$ and
$d_2+\dots+d_6\le8$ give $(d_4,d_5,d_6)=(1,2,1)$. In heads $121$ and $221$, $d_2+d_3\ge3$
gives $d_3=2$.

\subsection{Colours}
The \emph{colour} of a point is $\col(a,b)=(a+2b)\bmod 3$, which equals $(a-b)\bmod 3$.
The three points of a corner $K(a,b)$ have colours $\col(a,b)$, $\col(a,b)+1$ and
$\col(a,b)+2$ modulo $3$, so every corner contains exactly one point of each colour. This
colouring is from \cite[pp.~7--8]{CEG} (written there as $i-j\bmod 3$); the form $a+2b$ is
the one used by Veselinov \cite[Lemma~3.1]{Veselinov} for general sets of primes. Earlier,
\cite[p.~108]{GSW} had suggested that optimal sets might be related to $a-b\bmod 3$. Let
$P_c(n)$ be the set of points of $D_n$ of colour $c$ and $N_c(n)=\abs{P_c(n)}$. The
quantities $\gamma_c(n)$ and $g(n)$ are defined by~\eqref{eq:gamma} and~\eqref{eq:g}, and
we write
\[
  C_c(n)=N_c(n)-\gamma_c(n),\qquad \sigma_c(n)=C_c(n)-g(n)\ge0
\]
for the \emph{candidates} and their \emph{slacks}; $g(n)=\min_cC_c(n)$, so some slack is
zero. For integers $c,x$ we write $[c\equiv x]$ for $1$ if $c\equiv x\pmod 3$ and $0$
otherwise. 
\begin{example}\label{ex:1536}
The following table lists one threshold for each head, and $n=1536$. The column
``correction'' gives the colour with $\gamma_c=1$.
\begin{center}
\begin{tabular}{rlcccc}
\toprule
$n$ & rows $(\ell_0,\ell_1,\dots)$ & head & $(N_0,N_1,N_2)$ & correction & $g(n)=\tau(n)$\\
\midrule
$256$ & $(9,7,5,4,2,1)$ & $221$ & $(9,9,10)$ & $\gamma_2=1$ & $9$\\
$288$ & $(9,7,6,4,2,1)$ & $212$ & $(10,9,10)$ & $\gamma_2=1$ & $9$\\
$384$ & $(9,8,6,4,3,1)$ & $122$ & $(11,10,10)$ & $\gamma_0=1$ & $10$\\
$432$ & $(9,8,6,5,3,1)$ & $121$ & $(11,11,10)$ & -- & $10$\\
$1536$ & $(11,10,8,6,5,3,2)$ & $122$ & $(15,15,15)$ & $\gamma_2=1$ & $14$\\
\bottomrule
\end{tabular}
\end{center}
At $n=384$ the second correction already occurs, but it does not change the minimum, since
colours $1$ and $2$ have only $10$ points. At $n=1536$ each colour has $15$ points and the
first correction does not apply ($d_0=1$), so the formula of Chung, Erd\H{o}s and Graham gives
$15$; the second correction lowers the candidate of colour $2$ to $14$, and indeed
$\tau(1536)=14$ (Figure~\ref{fig:1536}). This is the first threshold where the two differ.
\end{example}

\subsection{The upper bound}
A point $p\in D$ is \emph{cornerless} in $D$ if it lies in no corner of $D$.

\begin{lemma}\label{lem:upper}
Let $n\ge1$.
\begin{enumerate}[label=(\alph*)]
\item For each $c$, the colour class $P_c(n)$ is a cover of $D_n$.
\item If $d_0=2$, the point $(\ell_0-1,0)$ is cornerless; hence $P_c(n)$ minus this point is
a cover for $c\equiv\ell_0-1$.
\item If the head is $122$, write $m=\ell_2$, so that $(\ell_0,\ell_1,\ell_2,\ell_3)=(m+3,m+2,m,m-2)$. Then
\[
  \bigl(P_{c}(n)\setminus\{(m,0),(m+1,1),(m-1,2)\}\bigr)\cup\{(m+1,0),(m-1,1)\},\qquad c\equiv m\equiv\ell_0,
\]
is a cover of $D_n$ with $N_c(n)-1$ points.
\end{enumerate}
Consequently $\tau(n)\le g(n)$ for every $n\ge1$.
\end{lemma}

\begin{proof}
(a) holds because every corner contains a point of each colour. (b) The point
$(\ell_0-1,0)$ is not the bottom-left point of a corner, since $(\ell_0,0)\notin D_n$; it is
not the bottom-right point of $K(\ell_0-2,0)$, since $(\ell_0-2,1)\notin D_n$ as
$\ell_1=\ell_0-2$; and it is not a top point, being in row $0$.

(c) The three removed points have colour $m\equiv m+3\pmod 3$. We list the corners
containing them. The point $(m,0)$ lies in $K(m,0)$ and $K(m-1,0)$ and in no other corner.
The point $(m+1,1)$ is not the bottom-left point of a corner (as $(m+2,1)\notin D_n$), nor the
bottom-right point (as $(m,2)\notin D_n$); it is the top point of $K(m+1,0)$ only. Likewise
$(m-1,2)$ lies only in $K(m-1,1)$, since $(m,2)\notin D_n$ and $(m-2,3)\notin D_n$. Of these
four corners, the added point $(m+1,0)$ meets $K(m,0)$ and $K(m+1,0)$, and the added point
$(m-1,1)$ meets $K(m-1,0)$ and $K(m-1,1)$. All corners not containing a removed point are still met by
$P_c(n)$. (The construction needs $m\ge2$, which holds since $\ell_3=m-2\ge0$.)

Parts (a)--(c) give a cover with $C_c(n)$ points for every $c$, so $\tau(n)\le g(n)$.
\end{proof}

Parts (a) and (b) are due to Chung, Erd\H{o}s and Graham \cite[p.~8]{CEG}: the condition
$d_0=2$ in (b) is their condition ``$(i,0)\in\Delta$ but $(i-1,1)\notin\Delta$'', and the
upper bound given by (a) and (b) is their inequality $f(k)\le g(k)$ \cite[(3)]{CEG}.
Part (c) is new.

Both corrections are local improvements at the right ends of the first rows. If $d_0=2$, the
last point of row $0$ lies in no corner and can be omitted from its colour class
(Lemma~\ref{lem:upper}(b)). If the head is $122$, the right ends of the first three rows admit
an exchange of three points for two (Lemma~\ref{lem:upper}(c), Figure~\ref{fig:1536}). Both
depend only on $\ell_0$ and the first three drops, so $\gamma_c$ is determined by the lengths
of the first four rows. The content of Theorem~\ref{thm:G1} is the lower bound
$\tau(n)\ge g(n)$: no cover does better than these two improvements.

\section{Tools for the lower bound}\label{sec:tools}

\subsection{Restrictions}
For $x,y\ge0$ write $n_{x,y}=\lfloor n/(2^x3^y)\rfloor$ and
$Q_{x,y}=\{(a,b): a\ge x,\ b\ge y\}$. The translation $\pi_{x,y}(a,b)=(a+x,b+y)$
multiplies weights by $2^x3^y$, so it maps $D_{n_{x,y}}$ bijectively onto
$D_n\cap Q_{x,y}$, and it maps corners to corners. It shifts colours:
$\col(\pi_{x,y}(p))\equiv\col(p)+x+2y\pmod 3$.

\begin{lemma}\label{lem:restrict}
Let $Y$ be a cover of $D_n$. Then $R_{x,y}(Y)=\pi_{x,y}^{-1}(Y\cap Q_{x,y})$ is a cover of
$D_{n_{x,y}}$, and $\abs{Y}=\abs{R_{x,y}(Y)}+\abs{Y\setminus Q_{x,y}}$. In particular, if
$\tau(n_{x,y})=g(n_{x,y})$, then $\abs{Y\setminus Q_{x,y}}\le\abs{Y}-g(n_{x,y})$.
\end{lemma}

\begin{proof}
A corner of $D_{n_{x,y}}$ is mapped by $\pi_{x,y}$ to a corner of $D_n$ inside $Q_{x,y}$,
which meets $Y\cap Q_{x,y}$.
\end{proof}

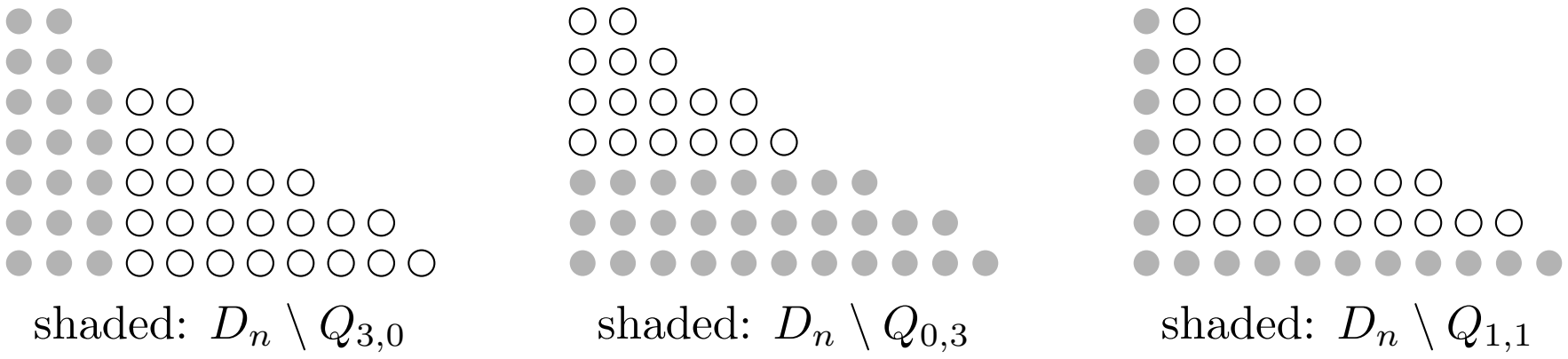
\begin{figure}[t]
\centering
\begin{tikzpicture}[scale=0.3]
\foreach \panel/\xs/\ys/\name in {0/3/0/{Q_{3,0}},1/0/3/{Q_{0,3}},2/1/1/{Q_{1,1}}}{
  \begin{scope}[xshift=\panel*14cm]
  \foreach \b/\len in {0/11,1/10,2/8,3/6,4/5,5/3,6/2}{
    \foreach \a in {1,...,\len}{
      \pgfmathtruncatemacro{\aa}{\a-1}
      \ifnum\aa<\xs
        \fill[gray!60] (\aa,\b) circle (0.32);
      \else\ifnum\b<\ys
        \fill[gray!60] (\aa,\b) circle (0.32);
      \else
        \draw (\aa,\b) circle (0.32);
      \fi\fi
    }
  }
  \node[font=\small] at (5,-1.6) {shaded: $D_n\setminus\name$};
  \end{scope}
}
\end{tikzpicture}
\caption{The three main cuts, drawn for $n=1536$. In each case the unshaded part is a
translate of the smaller staircase $D_{n_{x,y}}$.}
\label{fig:cuts}
\end{figure}

We call $R_{x,y}(Y)$ the \emph{restriction} of $Y$ to $Q_{x,y}$. The lower bound
compares the part $Y\setminus Q_{x,y}$ that is cut off with what the induction
hypothesis says about $R_{x,y}(Y)$. The three main cuts are shown in
Figure~\ref{fig:cuts}: the first three columns ($Q_{3,0}$), the first three rows
($Q_{0,3}$), and the first row and column ($Q_{1,1}$). We also use $Q_{x,0}$ for $x=1,2$,
$Q_{0,y}$ for $y=1,2,4$, and $Q_{1,4}$.

The three main cuts have one property in common. The translation $\pi_{x,y}$ adds $x+2y$ to
the colour, and $x+2y\equiv0\pmod 3$ for $(x,y)=(3,0),(0,3),(1,1)$. Hence the colour classes
of the smaller staircase are parts of the colour classes of $D_n$, and the formula $g$ can be
compared colour by colour on both sides. Cutting off a part of width three has a second
advantage: strips of width three are rigid when they carry the minimum number of points
(Section~\ref{sec:strips}).

\begin{example}\label{ex:restrict}
Let $Y$ be the cover of $D_{1536}$ with $14$ points from Figure~\ref{fig:1536}, and cut off
the first three rows. Here $n_{0,3}=\lfloor1536/27\rfloor=56$,
and the row lengths $(6,5,3,2)$ of $D_{56}$ are those of rows $3$--$6$ of $D_{1536}$. The
cover $Y$ has $9$ points in the first three rows, and the restriction $R_{0,3}(Y)$ has $5$
points; it is exactly the colour class $2$ of $D_{56}$ ($\pi_{0,3}$ adds $6\equiv0$ to the
colour). Since $\tau(56)=g(56)=5$, the restriction is a minimum cover of $D_{56}$, and the
inequality $9\le14-5$ of Lemma~\ref{lem:restrict} holds with equality.
\end{example}

\subsection{Candidate differences}\label{sec:diff}
To use Lemma~\ref{lem:restrict} we need $g(n)-g(n_{x,y})$, the amount by which the
formula drops when a cut is made. It is given by the following elementary identity: for
integers $a_c$, $\delta_c$ ($c=0,1,2$), with $\mu=\min_ca_c$,
\begin{equation}\label{eq:minmax}
  \min_ca_c-\min_c(a_c-\delta_c)=\max_c\bigl(\delta_c-(a_c-\mu)\bigr).
\end{equation}
We apply it with $a_c=C_c(n)$, so that $a_c-\mu=\sigma_c(n)$, and with $\delta_c$ the
contribution of the removed points to the candidate of colour $c$. In words: the drop of
$g$ is the largest, over the colours, of the contribution of the removed points to that
colour minus the slack of that colour.

The shift $\pi_{x,y}$ maps colour $c$ of $D_{n_{x,y}}$ to colour $c+x+2y$ of $D_n$, so
$P_c(n)\cap Q_{x,y}$ is the image of $P_{c-x-2y}(n_{x,y})$. Let
\[
  B_c(x,y)=\abs{P_c(n)\setminus Q_{x,y}}+\gamma_{c-x-2y}(n_{x,y})-\gamma_c(n)
\]
be the contribution of the removed points to the candidate of colour $c$; then
$C_c(n)=C_{c-x-2y}(n_{x,y})+B_c(x,y)$, and by~\eqref{eq:minmax}
\begin{equation}\label{eq:cutDiff}
  \Delta_{x,y}:=g(n)-g(n_{x,y})=\max_c\bigl(B_c(x,y)-\sigma_c(n)\bigr).
\end{equation}
Since the slacks are non-negative, $\Delta_{x,y}\le\max_cB_c(x,y)$, and equality requires the
maximum to be attained at a colour of slack $0$. We write $B(x,y)=(B_0(x,y),B_1(x,y),B_2(x,y))$.

Two cases are used most. For $n>55296$ and $1\le x\le3$, removing the first $x$ columns does
not change the corrections, since the first four row lengths all drop by $x$ and the drops are
unchanged; so $B_c(x,0)$ is the number of points of colour $c$ in the first $x$ columns.
When the first $y$ rows are removed, writing $\theta_b(c)$ for the number of points of colour
$c$ in row $b$, we have
\[
  B_c(0,y)=\theta_0(c)+\dots+\theta_{y-1}(c)+\gamma_{c-2y}(n_{0,y})-\gamma_c(n).
\]

\begin{example}
Continuing Example~\ref{ex:restrict}, let $n=1536$ and $y=3$. The colour counts of the first
three rows are $(9,10,10)$, $\gamma(1536)=(0,0,1)$, and $D_{56}$ has head $121$ and no
correction. Hence $B(0,3)=(9,10,9)$. Since $C(1536)=(15,15,14)$ and $\sigma(1536)=(1,1,0)$,
we get $\Delta_{0,3}=\max(9-1,\,10-1,\,9-0)=9$, in agreement with $g(1536)-g(56)=14-5$.
\end{example}

\subsection{The bottom-colour inequality}
The following inequality is the main new ingredient of the proof. For a colour $c$ let
$P^0_c(n)$ be the set of points of colour $c$ in row $0$ of $D_n$.

\begin{lemma}[Bottom-colour inequality]\label{lem:bottom}
Let $Y$ be a cover of $D_n$ and $c\in\{0,1,2\}$. Then
\[
  \abs{Y}\ \ge\ N_c(n)-\abs{P^0_c(n)\setminus Y}.
\]
In particular, if $Y$ contains every point of colour $c$ in row $0$, then
$\abs{Y}\ge N_c(n)$.
\end{lemma}

\begin{proof}
For each point $p=(a,b)$ of colour $c$ with $b\ge1$, let $K_p=K(a,b-1)$. Its points
$(a,b-1)$, $(a+1,b-1)$, $p$ have weights $\frac13\mathrm{wt}(p)$, $\frac23\mathrm{wt}(p)$,
$\mathrm{wt}(p)$, so $K_p$ is a corner of $D_n$, and their colours are $c+1$, $c+2$, $c$.
These $N_c(n)-\abs{P^0_c(n)}$ corners are pairwise disjoint: the colour of a common point
determines its position in both corners, and a point together with its position in a corner
determines the corner. None of them meets $P^0_c(n)$, since their only point of colour $c$
lies above row $0$. So $Y$ contains at least one point of each $K_p$, and in addition the
points of $Y\cap P^0_c(n)$, which gives
$\abs{Y}\ge N_c(n)-\abs{P^0_c(n)}+\abs{Y\cap P^0_c(n)}$.
\end{proof}

\begin{figure}[t]
\centering
\begin{tikzpicture}[scale=0.5]
\def\Ypts{(2,0),(5,0),(9,0),(0,1),(3,1),(6,1),(7,1),(1,2),(4,2),(2,3),(5,3),(0,4),(3,4),(1,5)}
\foreach \a/\b in {0/1,3/1,6/1,9/1,1/2,4/2,7/2,2/3,5/3,0/4,3/4,1/5}{
  \pgfmathtruncatemacro{\bb}{\b-1}\pgfmathtruncatemacro{\aa}{\a+1}
  \draw[line width=4.2pt,gray!30,line cap=round,line join=round] (\a,\b)--(\a,\bb)--(\aa,\bb);}
\foreach \b/\len in {0/11,1/10,2/8,3/6,4/5,5/3,6/2}{
  \foreach \x in {1,...,\len}{\pgfmathtruncatemacro{\xx}{\x-1}\draw[fill=white] (\xx,\b) circle (0.2);}}
\foreach \p in \Ypts {\fill \p circle (0.2);}
\foreach \p in {(2,0),(5,0),(8,0)}{\node[draw,minimum size=3.4mm,inner sep=0pt] at \p {};}
\end{tikzpicture}
\caption{Lemma~\ref{lem:bottom} for $n=1536$ and $c=2$. The $12$ points of colour $2$ above
row $0$ give $12$ pairwise disjoint corners (grey). The boxed points are the points of colour
$2$ in row $0$. The $14$-point cover of Figure~\ref{fig:1536} (filled) meets each grey corner
once and contains two of the three boxed points, so the inequality
$14\ge N_2(1536)-1$ holds with equality.}
\label{fig:restrict}
\end{figure}
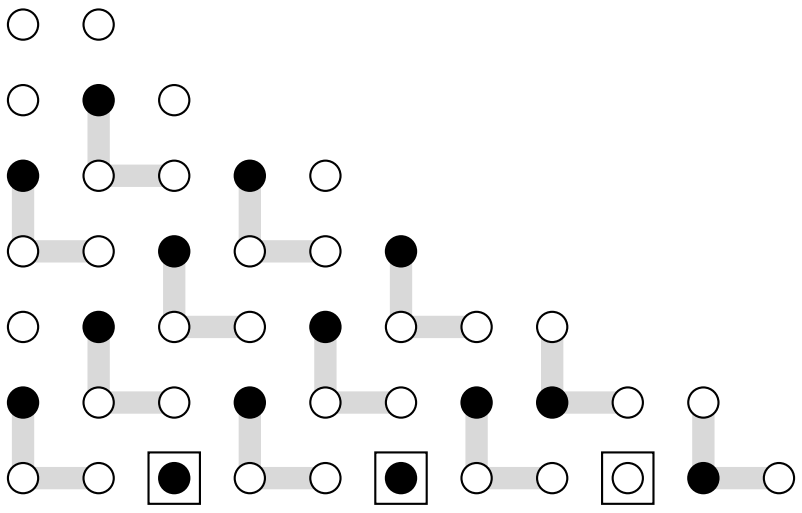

\begin{example}\label{ex:omega}
In Figure~\ref{fig:restrict}, the cover with $14$ points misses the point $(8,0)$ of colour
$2$ in row $0$; this is why it can have fewer than $N_2(1536)=15$ points. Each point of
colour $2$ that it misses above row $0$, namely $(9,1)$ and $(7,2)$, is paid for by a point
of another colour in the corner below it, namely $(9,0)$ and $(7,1)$.
\end{example}

Lemma~\ref{lem:bottom} is not used on $D_n$ itself but on restrictions. Its bottom row is
then some row $y$ of $D_n$, and it says how many points of a colour class of that row the
cover must miss.

\section{Strips of width three}\label{sec:strips}

\begin{figure}[t]
\centering
\begin{tikzpicture}[scale=0.62]
  \foreach \b/\len in {0/11,1/10,2/8}{
    \foreach \a in {1,...,\len}{\pgfmathtruncatemacro{\aa}{\a-1}\draw (\aa,\b) circle (0.2);}}
  \foreach \a in {0,...,5}{\draw[gray] (\a,3) circle (0.2);}
  \foreach \p in {(0,1),(1,2),(2,0),(3,1),(4,2),(5,0),(6,1),(7,1),(9,0),(2,3),(5,3)}{
    \fill \p circle (0.2);}
  \draw[dashed] (7.55,-0.45) rectangle (10.45,1.45);
  \node[font=\scriptsize] at (9,1.85) {cap};
  \foreach \a/\l in {0/\Mt,1/\Rt,2/\Lt,3/\Mt,4/\Rt,5/\Lt,6/\Mt,7/\Mt}{
    \node[font=\small] at (\a,-0.9) {$\l$};}
  \node[anchor=east,font=\scriptsize] at (-0.5,0) {lane $\Lt$ = row $0$};
  \node[anchor=east,font=\scriptsize] at (-0.5,1) {lane $\Mt$ = row $1$};
  \node[anchor=east,font=\scriptsize] at (-0.5,2) {lane $\Rt$ = row $2$};
  \node[anchor=east,font=\scriptsize,gray] at (-0.5,3) {row $3$};
  \node[anchor=east,font=\scriptsize] at (-0.5,-0.9) {word};
  \draw[thick,gray] (2,2)--(3,2); \draw[thick,gray] (2,2)--(2,3);
  \draw[thick,gray] (5,2)--(6,2); \draw[thick,gray] (5,2)--(5,3);
\end{tikzpicture}

\smallskip(a)\par\medskip
\begin{tikzpicture}[scale=0.62]
  \foreach \b/\len in {0/12,1/10,2/9,3/7}{
    \foreach \a in {1,...,\len}{\pgfmathtruncatemacro{\aa}{\a-1}\draw (\aa,\b) circle (0.2);}}
  \foreach \a in {0,...,6}{\pgfmathtruncatemacro{\cc}{mod(\a,3)}\node[font=\tiny,anchor=south] at (\a,3.25) {\cc};}
  \foreach \p in {(0,2),(1,0),(2,1),(3,2),(4,0),(5,1),(6,2),(7,0),(8,1),(9,1)}{\fill \p circle (0.2);}
  \foreach \p in {(1,3),(4,3)}{\fill \p circle (0.2); \draw[very thick] \p circle (0.34);}
  \foreach \a in {1,4}{\draw[thick,gray] (\a,2)--(\a+1,2); \draw[thick,gray] (\a,2)--(\a,3);}
  \foreach \a/\l in {0/\Rt,1/\Lt,2/\Mt,3/\Rt,4/\Lt,5/\Mt,6/\Rt,7/\Lt,8/\Mt}{\node[font=\small] at (\a,-0.9) {$\l$};}
  \draw[dashed] (8.55,-0.45) rectangle (10.45,1.45);
  \node[font=\scriptsize] at (9.5,1.85) {cap};
  \node[anchor=east,font=\scriptsize] at (-0.5,0) {row $0$};
  \node[anchor=east,font=\scriptsize] at (-0.5,1) {row $1$};
  \node[anchor=east,font=\scriptsize] at (-0.5,2) {row $2$};
  \node[anchor=east,font=\scriptsize] at (-0.5,3) {row $3$};
  \node[anchor=east,font=\scriptsize] at (-0.5,-0.9) {word};
\end{tikzpicture}

\smallskip(b)
\caption{Words force points of row $3$. (a) The first three rows of $D_{1536}$ with the
$14$-point cover of Figure~\ref{fig:1536} (filled points). They form a strip of type H
with $m=8$ full layers (columns $0,\dots,7$) and offset $1$; the cover has $m+o=9$ points
there, so the strip is at equality. (This cover is optimal, not a failure: it attains the
strip bound, but it does not satisfy the budgets of Section~\ref{sec:lower}.) Each full layer contains one point, so the word is
$\Mt\Rt\Lt\Mt\Rt\Lt\Mt\Mt$, and the single cap point $(9,0)$ is the point $(0,m+1)$ of
Lemma~\ref{lem:caps}(iii). The letters $\Mt$ in positions $3$ and $6$ force the points
$(2,3)$ and $(5,3)$ of row $3$ through the crossing corners drawn in grey
(Lemma~\ref{lem:crossing}). (b) Periodic forcing in head $212$ (schematic, $m=9$; the row
lengths $(12,10,9,7)$ are those of $n=2304$; the cornerless point $(11,0)$ is not part of the
strip of type A). The word is $\Rt\Lt\Mt\,\Rt\Lt\Mt\,\Rt\Lt\Mt$ and
the cap point is $(9,1)$. The letters $\Mt$ in positions $2$ and $5$ force $(1,3)$ and $(4,3)$
(circled), which are all the points of colour $1$ in row $3$ (colours shown above the row).
For an actual failure this contradicts Lemma~\ref{lem:nocolour}
(Proposition~\ref{prop:212}).}
\label{fig:strip}
\end{figure}
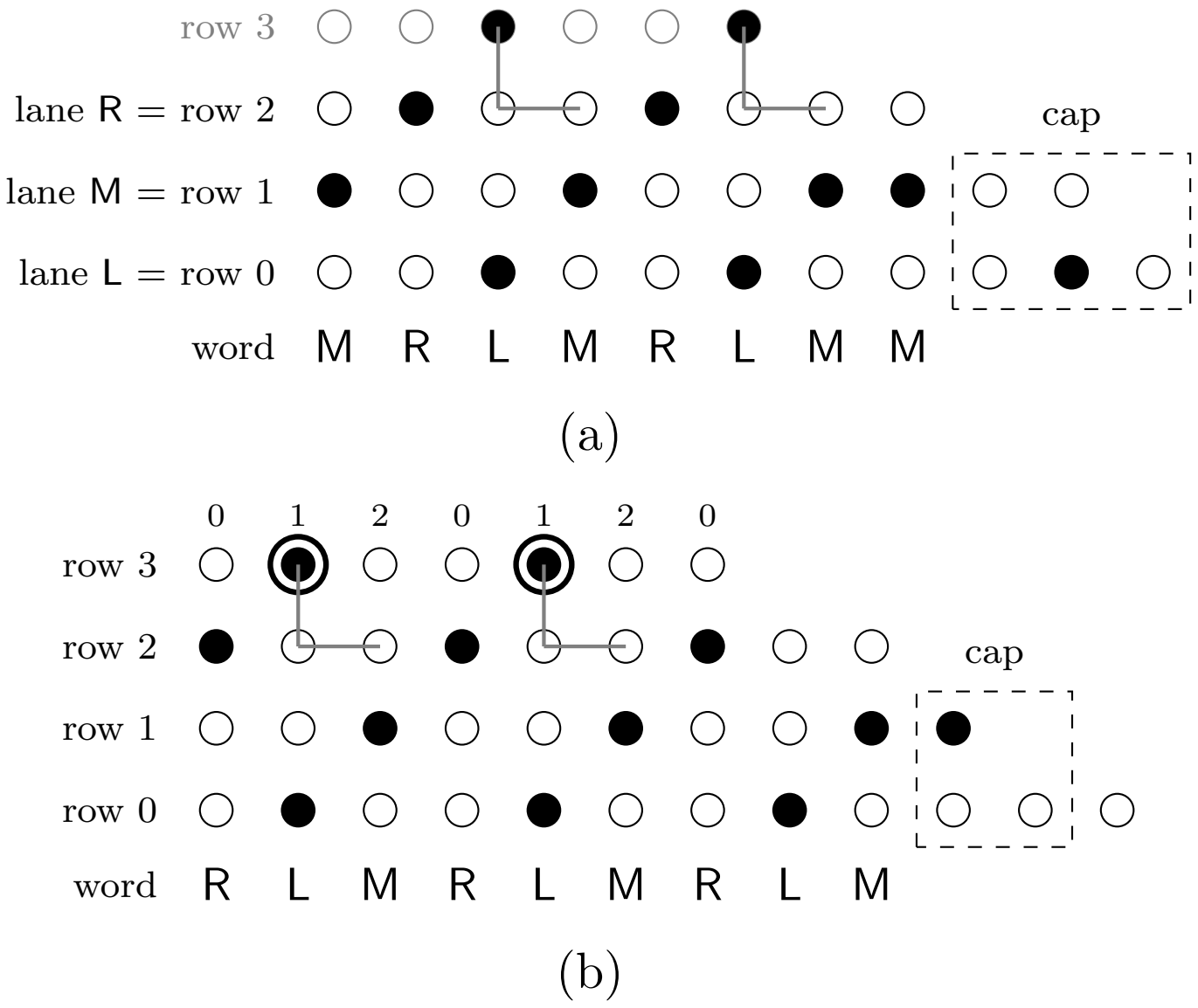

This section studies the part of a cover that lies in three consecutive lanes: the first
three columns, or the first three rows, of a staircase. Proposition~\ref{prop:strip}
gives a lower bound for the number of its points. Proposition~\ref{prop:equality}
describes the case of equality by a word in three letters, and
Lemmas~\ref{lem:identities}--\ref{lem:periodic} extract the consequences that are used in
Section~\ref{sec:lower}. Figure~\ref{fig:strip} shows an example.

Words arise as follows. In a strip of width three, a colour class has exactly one point in
each full layer, and from one layer to the next this point moves cyclically
$\Lt\to\Mt\to\Rt\to\Lt$ (to keep the colour, the lane must increase by one modulo $3$ when the
layer increases by one; this is checked directly for both the first three columns and the
first three rows). So the word of a colour class is a factor of $\Lt\Mt\Rt\Lt\Mt\Rt\cdots$,
which is the shape of $\beta^q=(\Rt\Lt\Mt)^q$. The strip bound $m+o$ says that a cover uses on
average at least one point per layer, and at equality the word records how the cover departs
from a colour class. The contradictions of Section~\ref{sec:lower} come from here: a point of
row $3$ forced by a letter $\Mt$ has the same colour as the $\Mt$ point forcing it, so if the
word of the first three rows looks like a colour class, the cover is forced to contain all
points of that colour class in row $3$.

\subsection{Strips and their caps}
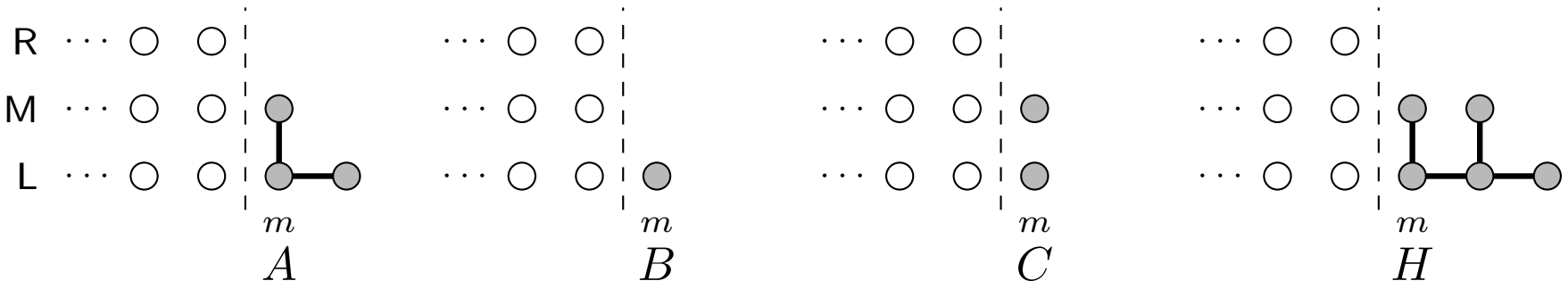
\begin{figure}[t]
\centering
\begin{tikzpicture}[scale=0.5]
\foreach \idx/\name/\ea/\eb/\ec/\corners in {0/A/2/1/0/1, 1/B/1/0/0/0, 2/C/1/1/0/0, 3/H/3/2/0/2}{
  \begin{scope}[xshift=\idx*5.6cm]
  \ifnum\corners>0 \draw[very thick] (2,0)--(3,0); \draw[very thick] (2,0)--(2,1); \fi
  \ifnum\corners>1 \draw[very thick] (3,0)--(4,0); \draw[very thick] (3,0)--(3,1); \fi
  \foreach \lane/\eta in {0/\ea,1/\eb,2/\ec}{
    \pgfmathtruncatemacro{\last}{1+\eta}
    \foreach \x in {0,...,\last}{
      \ifnum\x<2 \draw[fill=white] (\x,\lane) circle (0.2);
      \else \draw[fill=gray!55] (\x,\lane) circle (0.2); \fi}
    \node[font=\tiny] at (-0.8,\lane) {$\cdots$};}
  \draw[dashed] (1.5,-0.5)--(1.5,2.5);
  \node[font=\tiny,anchor=north] at (2,-0.35) {$m$};
  \node[font=\small] at (2,-1.3) {$\name$};
  \end{scope}}
\node[font=\scriptsize,anchor=east] at (-1.3,0) {$\Lt$};
\node[font=\scriptsize,anchor=east] at (-1.3,1) {$\Mt$};
\node[font=\scriptsize,anchor=east] at (-1.3,2) {$\Rt$};
\end{tikzpicture}
\caption{The four cap types. Each panel shows the ends of the three lanes ($\Lt,\Mt,\Rt$ from
bottom to top): left of the dashed line are the last two full layers $m-2$, $m-1$; the grey
points on the right form the cap. Thick lines are the corners inside the cap ($K(0,m)$, and
$K(0,m+1)$ in H). The offset $o$ is the least number of points meeting all corners inside the
cap: A has one such corner; the two corners of H share the point $(0,m+1)$, so one point
suffices; B and C have none.}
\label{fig:caps}
\end{figure}

The transposition $(a,b)\mapsto(b,a)$ maps corners to corners, so we may describe both the
first three columns and the first three rows of a staircase in the same language. A
\emph{strip} is a finite set $S\subseteq\{0,1,2\}\times\N$ such that, for some $m\ge1$
and some $\eta=(\eta_0,\eta_1,\eta_2)$,
\[
  S\cap(\{x\}\times\N)=\{x\}\times\{0,1,\dots,m+\eta_x-1\}\qquad(x=0,1,2).
\]
Here $x$ is the \emph{lane} and the second coordinate is the \emph{layer}. We name the lanes
$0,1,2$ by the letters $\Lt,\Mt,\Rt$. Layers $0,\dots,m-1$ are \emph{full}, and the points in
layers $\ge m$ form the \emph{cap}. The two strips that we use are:
\begin{center}
\begin{tabular}{lllll}
\toprule
strip & layer & lanes $\Lt,\Mt,\Rt$ & outside point of layer $i$ & types\\
\midrule
first three columns & row $b$ & columns $0,1,2$ & $(3,b)$ & A, B, C\\
first three rows & column $a$ & rows $0,1,2$ & $(a,3)$ & A, H\\
\bottomrule
\end{tabular}
\end{center}
The cap types are the following (Figure~\ref{fig:caps}); the last two rows of the table are
explained below.
\begin{center}
\begin{tabular}{lcccc}
\toprule
type & A & B & C & H\\
$(\eta_0,\eta_1,\eta_2)$ & $(2,1,0)$ & $(1,0,0)$ & $(1,1,0)$ & $(3,2,0)$\\
corners inside the cap & $K(0,m)$ & -- & -- & $K(0,m)$, $K(0,m+1)$\\
offset $o$ & 1 & 0 & 0 & 1\\
\bottomrule
\end{tabular}
\end{center}
By~\eqref{eq:vshapes}, the first three columns of $D_n$ form a strip of type A, B or C, with
$m=k-1$ for type A and $m=k$ for B and C. For the first three rows let $m=\ell_2$; by
Corollary~\ref{cor:heads} the excess lengths $(\ell_0-m,\ell_1-m)$ are $(3,1)$ for head
$212$, $(3,2)$ for heads $121$ and $122$, and $(4,2)$ for head $221$. In heads $212$ and
$221$ we have $d_0=2$, so the last point of row $0$ lies in no corner of $D_n$
(Lemma~\ref{lem:upper}(b)); we leave it out. What remains of the first three rows is then a
strip of type A for head $212$ and of type H for the other three heads.

In both cases $S$ consists of the points of $D$ in lanes $0,1,2$, except possibly a point that
lies in no corner of $D$, where $D$ is $D_n$ or its transpose; and $D$ is a down-set: with
$(x,i)$ it contains every $(x',i')$ with $x'\le x$ and $i'\le i$. Let $Y$ be a cover of $D$.
The corners of $D$ contained in $S$ are the \emph{internal} corners. They are the corners
$K(0,i)$, $K(1,i)$ with $i\le m-2$, which involve two full layers, and the \emph{cap
corners}, which contain a point of the cap. The cap corners are $K(0,m-1)$, $K(1,m-1)$ (the
latter only if $\eta_1\ge1$, i.e.\ not in type B), and the corners inside the cap listed in
the table. For $i\le m-2$ the corner $K(2,i)=\{(2,i),(3,i),(2,i+1)\}$ is a corner of $D$
whenever $(3,i)\in D$; it contains the \emph{outside point} $(3,i)$, and we call it a
\emph{crossing} corner.

\subsection{Masks and charges}
For a full layer $i$ let $A_i=\{x: (x,i)\in Y\}\subseteq\{\Lt,\Mt,\Rt\}$ be its \emph{mask}.
The internal corners
$K(0,i)$, $K(1,i)$ are met if and only if
\begin{equation}\label{eq:legal}
  (\Lt\in A_i \text{ or } \Mt\in A_i \text{ or } \Lt\in A_{i+1})\quad\text{and}\quad
  (\Mt\in A_i \text{ or } \Rt\in A_i \text{ or } \Mt\in A_{i+1});
\end{equation}
we then call $(A_i,A_{i+1})$ \emph{legal}. Let $\varphi(A)=1$ if $A=\emptyset$ and
$\varphi(A)=0$ otherwise. We think of $\abs{A}+\varphi(A)$ as the charge of a layer: an
empty layer has to be paid for by the next one.

\begin{lemma}\label{lem:charge}
For every mask $A$, $\abs{A}+\varphi(A)\ge1$. For every legal pair $(A,A')$,
\[
  \abs{A'}+\varphi(A')\ge1+\varphi(A).
\]
Equality holds in the second inequality if and only if either $A=\emptyset$ and
$A'=\{\Lt,\Mt\}$, or $A\ne\emptyset$ and $\abs{A'}+\varphi(A')=1$.
\end{lemma}

\begin{proof}
If $A=\emptyset$, legality forces $\Lt,\Mt\in A'$. Otherwise the right side is $1$.
\end{proof}

Summing the inequality of Lemma~\ref{lem:charge} over the full layers gives the
telescoping bound
\begin{equation}\label{eq:telescope}
  \sum_{i=0}^{m-1}\abs{A_i}\ \ge\ m-\varphi(A_{m-1}),
\end{equation}
with equality if and only if $\abs{A_0}+\varphi(A_0)=1$ and every step is an equality
step. The deficit $\varphi(A_{m-1})$ is recovered in the cap.

\begin{lemma}[Caps]\label{lem:caps}
Let $Y\cap S$ meet every internal corner of $S$, and let $\kappa$ be the number of points
of $Y$ in the cap. Then $\kappa\ge o+\varphi(A_{m-1})$, where $o$ is the offset of the
cap type. Suppose that $\kappa=o+\varphi(A_{m-1})$ and that $A_{m-1}$ is
$\emptyset$, a singleton or $\{\Lt,\Mt\}$. Then:
\begin{enumerate}[label=(\roman*)]
\item type B: if $A_{m-1}$ is a singleton, it is $\{\Lt\}$ or $\{\Mt\}$;
\item type C: $A_{m-1}$ is $\{\Mt\}$ or $\{\Lt,\Mt\}$, and $\kappa=0$;
\item type H: $A_{m-1}$ is $\{\Mt\}$ or $\{\Lt,\Mt\}$, and the only cap point of $Y$ is
$(0,m+1)$.
\end{enumerate}
\end{lemma}

Items (i)--(iii) say which last masks are compatible with equality; they are used only
through Proposition~\ref{prop:equality}.

\begin{proof}
The corners inside the cap (see the table) must be met by cap points, and no cap point
meets both $K(0,m)$ and $K(0,m+1)$ except $(0,m+1)$; hence $\kappa\ge o$. If
$A_{m-1}=\emptyset$, then $K(0,m-1)=\{(0,m-1),(1,m-1),(0,m)\}$ forces $(0,m)\in Y$ and,
when $\eta_1\ge1$, $K(1,m-1)=\{(1,m-1),(2,m-1),(1,m)\}$ forces $(1,m)\in Y$. This gives
$\kappa\ge1$ in type B, $\kappa\ge2$ in types A and C, and $\kappa\ge3$ in type H, since
neither $(0,m)$ nor $(1,m)$ meets $K(0,m+1)$. Hence $\kappa\ge o+\varphi(A_{m-1})$ in all
cases, and equality with $A_{m-1}=\emptyset$ is impossible in types C and H.

Now suppose $\kappa=o+\varphi(A_{m-1})$. If $A_{m-1}\ne\emptyset$, then $\kappa=o$. In types
B and C, $Y$ has no cap point, so $K(0,m-1)$ requires $\Lt\in A_{m-1}$ or
$\Mt\in A_{m-1}$, and in type C $K(1,m-1)$ also requires $\Mt\in A_{m-1}$ or
$\Rt\in A_{m-1}$; this gives (i) and (ii). In type H the single cap point meets both
$K(0,m)$ and $K(0,m+1)$, so it is $(0,m+1)$; it lies in neither $K(0,m-1)$ nor $K(1,m-1)$,
and (iii) follows as in (ii).
\end{proof}

\begin{proposition}[Strip bound]\label{prop:strip}
If $Y$ meets every internal corner of $S$, then $\abs{Y\cap S}\ge m+o$.
\end{proposition}

\begin{proof}
Add~\eqref{eq:telescope} and Lemma~\ref{lem:caps}.
\end{proof}

\subsection{Equality and words}
Suppose now that $\abs{Y\cap S}=m+o$. Then equality holds in~\eqref{eq:telescope} and in
Lemma~\ref{lem:caps}. By the equality case of Lemma~\ref{lem:charge}, every full mask is
$\emptyset$, a singleton, or $\{\Lt,\Mt\}$; every $\emptyset$ that is not the last full
layer is followed by $\{\Lt,\Mt\}$; and every $\{\Lt,\Mt\}$ is preceded by $\emptyset$ (an
initial $\{\Lt,\Mt\}$ is excluded by $\abs{A_0}+\varphi(A_0)=1$).

Define the \emph{normalized letter} of such a mask by $\nu(\{\Lt\})=\nu(\emptyset)=\Lt$,
$\nu(\{\Mt\})=\nu(\{\Lt,\Mt\})=\Mt$ and $\nu(\{\Rt\})=\Rt$, and the \emph{word}
$w=\nu(A_0)\nu(A_1)\cdots\nu(A_{m-1})$. Normalization replaces each pair $\emptyset,\{\Lt,\Mt\}$ by $\{\Lt\},\{\Mt\}$, which changes neither the number of selected points in any
lane nor any lane-$2$ point; a terminal $\emptyset$, whose letter $\Lt$ carries no point, is
accounted for in Proposition~\ref{prop:equality}. A legal pair of singletons is one of
\begin{equation}\label{eq:grammar}
  \Lt\to\Mt,\qquad \Mt\to\Lt,\ \Mt\to\Mt,\ \Mt\to\Rt,\qquad \Rt\to\Lt,
\end{equation}
since of the two corners $K(0,i)$, $K(1,i)$, the mask $\{\Lt\}$ meets only $K(0,i)$ and
$\{\Rt\}$ meets only $K(1,i)$. Normalization keeps consecutive pairs legal: legality of
$(A,A')$ is preserved when $A'$ is enlarged, the pair $(\{\Lt\},\{\Mt\})$ is legal, and so is
$\{\Mt\}$ followed by any mask. Hence $w$ is a
\emph{valid} word, i.e.\ all its consecutive pairs are in~\eqref{eq:grammar}.

\begin{figure}[h]
\centering
\begin{tikzpicture}[>=stealth,node distance=2.2cm,every node/.style={circle,draw,minimum size=7mm}]
  \node (M) at (0,0) {$\Mt$};
  \node (L) at (-1.9,-1.2) {$\Lt$};
  \node (R) at (1.9,-1.2) {$\Rt$};
  \draw[->,thick] (L) to[bend left=25] (M);
  \draw[->,thick] (M) to[bend left=25] (L);
  \draw[->,thick] (M) to[bend left=25] (R);
  \draw[->,thick] (R) to[bend left=20] (L);
  \draw[->,thick] (M) to[out=60,in=120,looseness=6] (M);
\end{tikzpicture}
\caption{The grammar~\eqref{eq:grammar}: valid words are the walks in this directed graph.
The block $\Rt\Lt\Mt$ is the cycle $\Rt\to\Lt\to\Mt\to\Rt$; a letter $\Mt$ may stay on its
loop.}
\label{fig:grammar}
\end{figure}
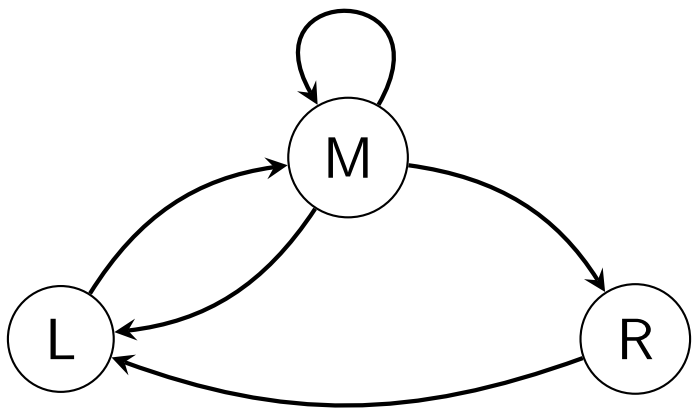

\begin{example}
In the sequence of masks $\{\Mt\},\emptyset,\{\Lt,\Mt\},\{\Rt\},\{\Lt\}$ every consecutive
pair is legal, the inequality of Lemma~\ref{lem:charge} is an equality at every step, and
$\sum\abs{A_i}=5=m$. Replacing $\emptyset,\{\Lt,\Mt\}$ by $\{\Lt\},\{\Mt\}$ gives the word
$\Mt\Lt\Mt\Rt\Lt$, a walk in Figure~\ref{fig:grammar}.
\end{example}

\begin{proposition}[Equality structure]\label{prop:equality}
Let $\abs{Y\cap S}=m+o$ and let $w$ be the word of $Y$. There are $\kappa_0,\kappa_1\ge0$
with $\kappa_0+\kappa_1=o$ such that
\[
  \#_\Lt(w)+\kappa_0,\quad \#_\Mt(w)+\kappa_1,\quad \#_\Rt(w)
\]
are the numbers of points of $Y$ in lanes $0$, $1$, $2$ of $S$. Moreover, the last letter
of $w$ is $\Lt$ or $\Mt$ for type B, is $\Mt$ for type C, and is $\Mt$ with
$(\kappa_0,\kappa_1)=(1,0)$ for type H. Finally,
for every full layer $i$, $(2,i)\in Y$ if and only if $w_i=\Rt$.
\end{proposition}

\begin{proof}
Let $\epsilon=\varphi(A_{m-1})$. By the discussion above, the full layers contain
$\#_\Lt(w)-\epsilon$, $\#_\Mt(w)$ and $\#_\Rt(w)$ points of $Y$ in lanes $0$, $1$, $2$: a pair
$\emptyset,\{\Lt,\Mt\}$ contributes one point to each of lanes $0$ and $1$, like its
letters $\Lt\Mt$; a singleton contributes its letter; and a terminal $\emptyset$ has the
letter $\Lt$ but no point. By equality in Lemma~\ref{lem:caps} the cap contains $o+\epsilon$
points of $Y$, all in lanes $0$ and $1$ (as $\eta_2=0$), and if $\epsilon=1$ one of them is
$(0,m)$, which is forced by $K(0,m-1)$. Let $\kappa_1$ be the number of cap points in lane
$1$ and $\kappa_0$ the number in lane $0$, minus $\epsilon$. Then $\kappa_0,\kappa_1\ge0$,
$\kappa_0+\kappa_1=o$, and the lane counts are as stated.

The last letters follow from Lemma~\ref{lem:caps}. In type B, (i) excludes $A_{m-1}=\{\Rt\}$.
In type C, (ii) gives the letter $\Mt$, and $o=0$. In type H, (iii)
gives the letter $\Mt$, $\epsilon=0$, and a single cap point in lane $0$. Finally, a lane-$2$ point lies in a full
layer $i$ only if $A_i=\{\Rt\}$, that is, $w_i=\Rt$.
\end{proof}

In Figure~\ref{fig:strip} we have $(\#_\Lt,\#_\Mt,\#_\Rt)=(2,4,2)$ and
$(\kappa_0,\kappa_1)=(1,0)$, so rows $0,1,2$ contain $3$, $4$ and $2$ points of $Y$.

We use two identities for valid words. Write $\#_X(w)$ for the number of letters $X$ in $w$,
$e_{XY}(w)$ for the number of factors $XY$, and $f_X(w),\lambda_X(w)\in\{0,1\}$ for the
indicators that $w$ begins, respectively ends, with $X$.

\begin{lemma}\label{lem:identities}
For every valid word $w$,
\begin{align}
  \#_\Lt(w)+\lambda_\Rt(w)&=\#_\Rt(w)+e_{\Mt\Lt}(w)+f_\Lt(w),\label{eq:id1}\\
  \#_\Mt(w)+\lambda_\Lt(w)&=\#_\Lt(w)+e_{\Mt\Mt}(w)+f_\Mt(w).\label{eq:id2}
\end{align}
\end{lemma}

\begin{proof}
By~\eqref{eq:grammar} every $\Lt$ is either initial or preceded by $\Rt$ or $\Mt$, and every
$\Rt$ is either final or followed by $\Lt$; this gives~\eqref{eq:id1}. Every $\Mt$ is
either initial or preceded by $\Lt$ or $\Mt$, and every $\Lt$ is either final or followed
by $\Mt$; this gives~\eqref{eq:id2}.
\end{proof}

Adding the two identities and using $\lambda_\Lt+\lambda_\Mt+\lambda_\Rt=1$ ($w$ is non-empty), we
get
\begin{equation}\label{eq:id3}
  \#_\Mt(w)-f_\Mt(w)-\lambda_\Mt(w)=\#_\Rt(w)-1+e_{\Mt\Lt}(w)+e_{\Mt\Mt}(w)+f_\Lt(w).
\end{equation}
The left side is the lower bound for the number of forced crossing points in
Lemma~\ref{lem:crossing}(b) below. Thus every factor $\Mt\Lt$, every factor $\Mt\Mt$, and an
initial $\Lt$ each force one more crossing point.

For example, $w=\Mt\Rt\Lt\Mt\Rt\Lt\Mt\Mt$ has $e_{\Mt\Lt}=f_\Lt=\lambda_\Rt=0$ and
$e_{\Mt\Mt}=f_\Mt=1$, $\lambda_\Lt=0$, in accordance with $2+0=2+0+0$ and $4+0=2+1+1$.
Write $\beta^q=(\Rt\Lt\Mt)^q$ for the word consisting of $q$ blocks $\Rt\Lt\Mt$.

The following lemma is the common tool for all arguments in Section~\ref{sec:lower} that
determine a word from its letter counts. By~\eqref{eq:id1} we always have
$\#_\Lt(w)+\lambda_\Rt(w)\ge\#_\Rt(w)$; the lemma treats the case of equality.

\begin{lemma}[Word lemma]\label{lem:blocks}
Let $w$ be a non-empty valid word with $\#_\Lt(w)+\lambda_\Rt(w)=\#_\Rt(w)$. Then
$e_{\Mt\Lt}(w)=f_\Lt(w)=0$, and $w=uv$, where $u$ is a concatenation, in some order, of $r$
blocks $\Rt\Lt\Mt$ and $\alpha$ single letters $\Mt$, and $v\in\{\varnothing,\Rt,\Rt\Lt\}$.
Moreover $\#_\Mt(w)=r+\alpha$, $e_{\Mt\Mt}(w)+f_\Mt(w)=\alpha$, $f_\Mt(w)=1$ if and only if
$w$ begins with a single $\Mt$, and the remaining quantities are determined by $v$:
\begin{center}
\begin{tabular}{cccccc}
\toprule
$v$ & $\#_\Lt$ & $\#_\Rt$ & $\lambda_\Mt$ & $\lambda_\Rt$ & $\lambda_\Lt$\\
\midrule
$\varnothing$ & $r$ & $r$ & $1$ & $0$ & $0$\\
$\Rt$ & $r$ & $r+1$ & $0$ & $1$ & $0$\\
$\Rt\Lt$ & $r+1$ & $r+1$ & $0$ & $0$ & $1$\\
\bottomrule
\end{tabular}
\end{center}
In particular, if $\#_\Lt(w)=\#_\Rt(w)=q$ and $w$ ends with $\Mt$, then $w=\beta^q$ when
$\#_\Mt(w)=q$, and $w=\beta^i\Mt\beta^j$ with $i+j=q$ when $\#_\Mt(w)=q+1$.
\end{lemma}

\begin{proof}
By~\eqref{eq:id1}, $e_{\Mt\Lt}+f_\Lt=0$. Hence no $\Lt$ is initial and no $\Lt$ follows
$\Mt$, so every $\Lt$ follows an $\Rt$; by the grammar, every $\Rt$ that is not final is
followed by $\Lt$, and every $\Lt$ that is not final by $\Mt$. Reading $w$ from left to right
gives the decomposition. The entries of the table are read off directly: each block contains
one letter of each kind, and blocks and single letters $\Mt$ end with $\Mt$. A factor
$\Mt\Mt$ occurs exactly before each single $\Mt$ that is not initial, so
$e_{\Mt\Mt}=\alpha-f_\Mt$. For the last sentence, ending with $\Mt$ means $v=\varnothing$,
so $r=q$ and $\alpha=\#_\Mt-q$.
\end{proof}

In the running example, $w=\Mt\Rt\Lt\Mt\Rt\Lt\Mt\Mt$ satisfies the hypothesis ($2+0=2$):
$u=\Mt\cdot\Rt\Lt\Mt\cdot\Rt\Lt\Mt\cdot\Mt$, $r=2$, $\alpha=2$, $v=\varnothing$, and
$e_{\Mt\Mt}+f_\Mt=1+1=2$.

In general the word is a normalized record of $Y$. The next lemma says when it is literal.

\begin{lemma}[Literal words]\label{lem:literal}
In the situation of Proposition~\ref{prop:equality}, suppose that
$e_{\Mt\Lt}(w)=f_\Lt(w)=0$. Then every full layer contains exactly one point of $Y$, and
$w_i$ is the lane of that point.
\end{lemma}

\begin{proof}
An empty mask in layer $0$ would give an initial $\Lt$. An empty mask $A_i$ with $i\ge1$ is
preceded by a mask $A$ such that $(A,\emptyset)$ is legal, so $A$ meets both $\{\Lt,\Mt\}$
and $\{\Mt,\Rt\}$; as $A$ is $\emptyset$, a singleton or $\{\Lt,\Mt\}$, its letter is $\Mt$,
and since $\nu(\emptyset)=\Lt$ we get a factor $\Mt\Lt$. So there is no empty mask, and
since every $\{\Lt,\Mt\}$ is preceded by $\emptyset$, there is no mask $\{\Lt,\Mt\}$ either.
\end{proof}

\subsection{Crossing points}
The crossing corner $K(2,i)$ of two full layers forces its outside point whenever lane~$2$
is empty in both layers. By the last statement of Proposition~\ref{prop:equality}, this
can be read off from the word.

\begin{lemma}[Forced crossings]\label{lem:crossing}
In the situation of Proposition~\ref{prop:equality}:
\begin{enumerate}[label=(\alph*)]
\item If $0\le i\le m-2$, $(3,i)\in D$, $w_i\ne\Rt$ and $w_{i+1}\ne\Rt$, then $(3,i)\in Y$.
This applies in particular when $w_{i+1}=\Mt$.
\item Suppose that $m\ge2$ and $(3,i)\in D$ for all $i\le m-3$. Then lane~$3$, the set of
outside points $(3,i)\in D$, contains at least
$\#_\Mt(w)-f_\Mt(w)-\lambda_\Mt(w)$ points of $Y$. If it contains exactly that many, then
every point $(3,i)\in Y$ satisfies $w_{i+1}=\Mt$.
\end{enumerate}
\end{lemma}

\begin{proof}
(a) By Proposition~\ref{prop:equality}, $(2,i),(2,i+1)\notin Y$, so the crossing corner
$K(2,i)$ forces $(3,i)$. If $w_{i+1}=\Mt$ then $w_i\in\{\Lt,\Mt\}$ by~\eqref{eq:grammar}.

(b) Each letter $\Mt$ in a position $j$ with $1\le j\le m-2$ forces the point $(3,j-1)$ by
(a), and these points are distinct. The letters $\Mt$ not counted are an initial one
(which has no predecessor) and a final one (whose point $(3,m-2)$ need not lie in $D$);
this gives the bound. At equality, $Y$ has no points in lane~$3$ other than the forced
ones.
\end{proof}

\begin{lemma}[Periodic forcing]\label{lem:periodic}
In the situation of Proposition~\ref{prop:equality}, let $m_3=\#\{i:(3,i)\in D\}$ be the
number of points of $D$ in lane $3$, suppose $m_3\le m-1$, and let $u$ be the prefix of $w$ of
length $m_3+1$.
\begin{enumerate}[label=(\alph*)]
\item If $u$ is a prefix of $\Rt\Lt\Mt\Rt\Lt\Mt\cdots$, then $Y$ contains every point
$(3,i)\in D$ with $i\equiv1\pmod 3$.
\item If $u$ is a prefix of $\Mt\Rt\Lt\Mt\Rt\Lt\cdots$, then $Y$ contains every point
$(3,i)\in D$ with $i\equiv2\pmod 3$.
\end{enumerate}
\end{lemma}

\begin{proof}
Let $(3,i)\in D$; then $i\le m_3-1\le m-2$, and $w_{i+1}$ is a letter of $u$. In (a),
$w_{i+1}=\Mt$ if and only if $i+1\equiv2$, i.e.\ $i\equiv1$; in (b), if and only if
$i+1\equiv0$, i.e.\ $i\equiv2$. By Lemma~\ref{lem:crossing}(a) these points lie in $Y$.
\end{proof}

\section{The lower bound: the induction step}\label{sec:lower}

\subsection{Setting}
Throughout this section $n>55296$ is an integer, and we assume
\begin{equation}\label{eq:IH}
  \tau(r)=g(r)\qquad\text{for all integers } 256\le r<n.
\end{equation}
All restrictions to which we apply the induction hypothesis are to quadrants $Q_{x,y}$
with
\[
(x,y)\in\{(1,0),\,(2,0),\,(3,0),\,(0,1),\,(0,2),\,(0,3),\,(0,4),\,(1,4)\};
\]
for these $256\le n_{x,y}<n$ (the smallest is $n_{1,4}=\lfloor n/162\rfloor\ge341$), so
\eqref{eq:IH} applies to them. We also use $n_{1,1}=\lfloor n/6\rfloor\ge 9216$, but not
the induction hypothesis for it. The drop patterns~\eqref{eq:tails} hold for $D_n$ and
for $D_{n_{1,1}}$, since both cutoffs are at least $6912$. These facts, and $h_0\ge10$
(as $n\ge3^9$), already hold for $n\ge41472$; we have not tried to lower the threshold
$55296$, since the finite base is easily checked.

A \emph{failure} is a cover $Y$ of $D_n$ with $\abs{Y}<g(n)$. We shall show that there is
none. From now on we fix a failure $Y$; every contradiction below is derived from $Y$ and its
restrictions, and no extremal choice of $Y$ is needed.

\subsection{Plan of the proof}\label{sec:plan}
\begin{figure}[t]
\centering
\begin{tikzpicture}[>=stealth,
  box/.style={draw,rounded corners=2pt,align=center,font=\scriptsize,text width=4.1cm,inner sep=3pt},
  bad/.style={box,fill=gray!15}]
  \node[box,text width=6.2cm] (top) at (0,0) {failure $Y$: $\abs{Y}<g(n)$\\remove the first three rows: strip bound~\eqref{eq:hstrip}};
  \node[bad] (a1) at (-4.7,-1.7) {heads $121$, $221$\\one more point (Proposition~\ref{prop:lossless})};
  \node[box] (b1) at (0,-1.7) {head $212$\\budget $X_3\le X_2-1$ (Lemma~\ref{lem:212budget})};
  \node[box] (b2) at (0,-3.2) {by~\eqref{eq:Mforce2}: no $\Mt\Lt$, $\Mt\Mt$\\periodic word (Lemma~\ref{lem:212words})};
  \node[bad] (b3) at (0,-4.7) {a full colour in row $3$ (Lemma~\ref{lem:periodic})\\contradicts Lemma~\ref{lem:nocolour}};
  \node[box] (c1) at (4.7,-1.7) {head $122$\\budget: words $\beta^i\Mt\beta^j$ (Lemma~\ref{lem:122counts})};
  \node[bad] (c3) at (4.7,-3.2) {$i=0$ or $j=0$:\\as for head $212$};
  \node[box] (c4) at (4.7,-4.7) {$0<i<q$: three columns (Proposition~\ref{prop:vertical})\\cuts $Q_{1,1}$, $Q_{1,4}$: $X_3+[z\in Y]\le q$\\(Lemma~\ref{lem:fourth})};
  \node[bad] (c5) at (4.7,-6.2) {corner $K(m{-}4,3)$ not met};
  \draw[->] (top.south) -- ++(0,-0.35) -| (a1.north);
  \draw[->] (top.south) -- (b1.north);
  \draw[->] (top.south) -- ++(0,-0.35) -| (c1.north);
  \draw[->] (b1)--(b2); \draw[->] (b2)--(b3);
  \draw[->] (c1)--(c3); \draw[->] (c3)--(c4); \draw[->] (c4)--(c5);
\end{tikzpicture}
\caption{Structure of the lower-bound proof. Shaded boxes are where a contradiction is
reached.}
\label{fig:plan}
\end{figure}
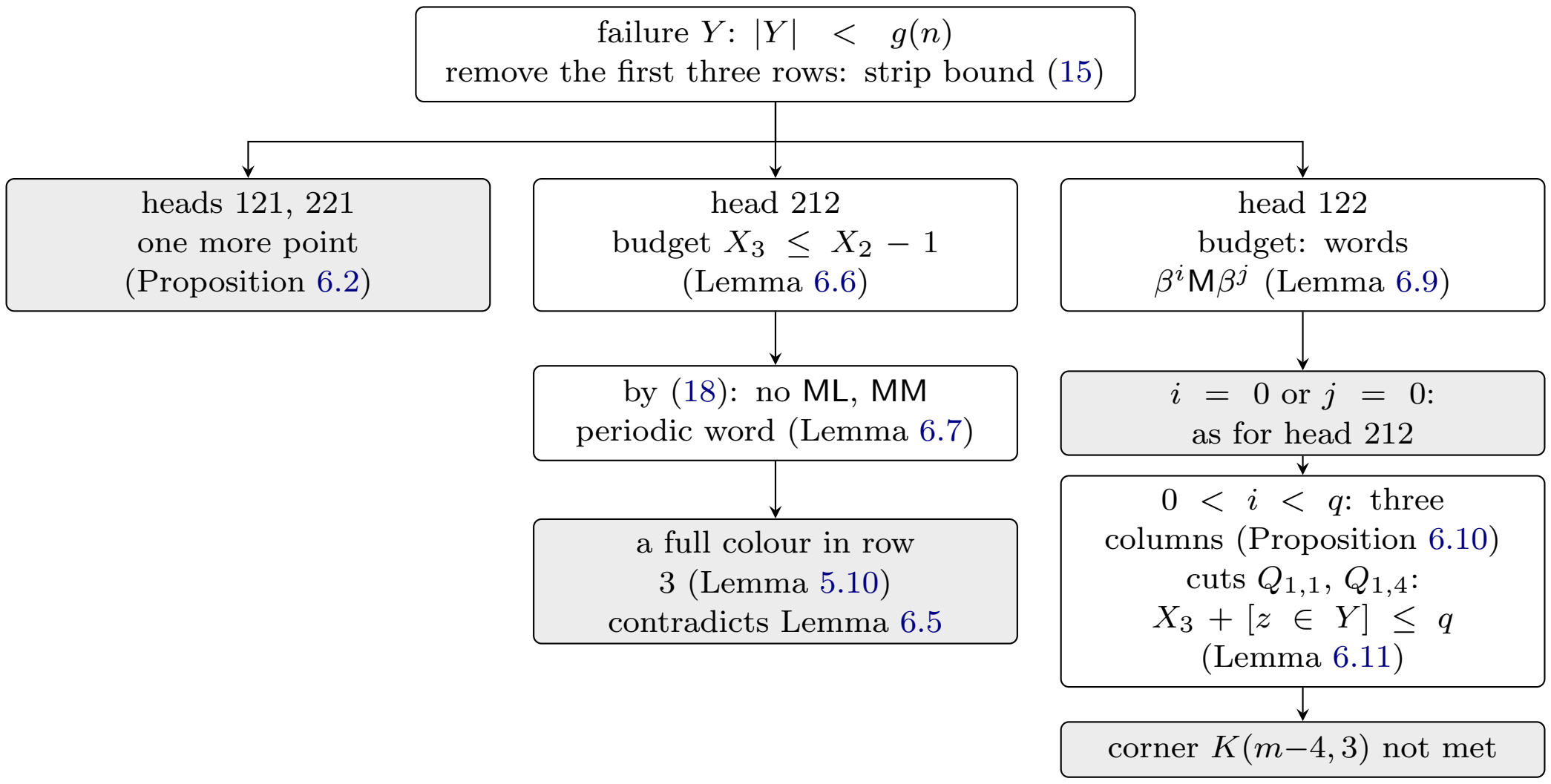

By Corollary~\ref{cor:heads} the head of $D_n$ is $121$, $221$, $212$ or $122$;
Figure~\ref{fig:plan} shows the structure of the argument. Section~\ref{sec:rows} removes the
first three rows. This excludes heads $121$ and $221$ (Proposition~\ref{prop:lossless}); for
heads $212$ and $122$ it shows that the strip of the first three rows is at equality, so that
the cover is described there by a word, and it gives budgets for the row counts
(Lemmas~\ref{lem:hfail}--\ref{lem:nocolour}). For head $212$ (Section~\ref{sec:212}) the
budgets exclude the factors $\Mt\Lt$ and $\Mt\Mt$, so the word is periodic and forces a whole
colour class of row $3$, contradicting the bottom-colour inequality. For head $122$
(Section~\ref{sec:122}) the budgets leave the words $\beta^i\Mt\beta^j$. The two extreme
cases are again excluded by periodic forcing; the intermediate ones need information on the
first column (Proposition~\ref{prop:vertical}) and a budget for the fourth row obtained by
cutting off the first row and column (Lemma~\ref{lem:fourth}), and the argument ends with a
corner that is not met.

\subsection{Corrections of the restricted staircases}
The budgets require the corrections of the staircases $D_{n_{0,y}}$ and $D_{n_{1,1}}$.
Table~\ref{tab:corr} lists those that are used. Each entry gives the head of the
restricted staircase and the colour carrying its correction, expressed in the colouring
of $D_n$ (that is, transported back by the translation $\pi_{x,y}$) as a residue modulo
$3$ in terms of $m=\ell_2(n)$; a dash means that the correction is $0$.

\begin{table}[h]
\centering
\small
\begin{tabular}{lcccccc}
\toprule
head of $D_n$ & $D_n$ & $D_{n_{0,1}}$ & $D_{n_{0,2}}$ & $D_{n_{0,3}}$ & $D_{n_{0,4}}$ & $D_{n_{1,1}}$\\
\midrule
$121$ & -- & & & $221$ or $212$;\ $m+1$ & & \\
$221$ & $m$ & & & $212$;\ $m+1$ & & \\
$122$ & $m$ & $221$;\ $m$ & $212$;\ $m$ & $121$;\ -- & & $221$;\ $m$\\
$212$ & $m+2$ & & $212$ or $221$;\ $m$ & & \shortstack{$212$ or $221$;\ $m+1$\\ or $121$;\ --} & \\
\bottomrule
\end{tabular}
\caption{Heads and corrected colours of restricted staircases ($n\ge6912$, and
$n_{1,1}\ge6912$ for the last column). An entry gives the head of the restricted staircase
and the colour of $D_n$ on which its correction lies; -- means no correction. Blank cells are
not used in the proof.}
\label{tab:corr}
\end{table}

\begin{proof}[Derivation of Table~\ref{tab:corr}]
$D_{n_{0,y}}$ has row lengths $\ell_y,\ell_{y+1},\dots$, hence head
$(d_y,d_{y+1},d_{y+2})$, and these drops are given by~\eqref{eq:tails}. By~\eqref{eq:gamma}
its correction lies on its colour $\ell_y-1$ if $d_y=2$, and on its colour $\ell_y$ if its
head is $122$; in the colouring of $D_n$ these are $\ell_y-1+2y$ and $\ell_y+2y$. The
staircase $D_{n_{1,1}}$ has row lengths $\ell_{b+1}-1$, and $\pi_{1,1}$ preserves colours.
For example, in head $122$ the row lengths of $D_n$ begin $(m+3,m+2,m,m-2,m-3,m-5)$
by~\eqref{eq:tails}; so $D_{n_{0,1}}$ has head $221$ and corrected colour
$\ell_1-1+2=m+3\equiv m$, and $D_{n_{1,1}}$ has rows $(m+1,m-1,m-3,m-4,\dots)$, head $221$
and corrected colour $(m+1)-1=m$. In head $212$, by~\eqref{eq:tails}, either $d_3=1$ and
$(d_2,d_3,d_4)=(2,1,2)$, or $d_3=2$, $(d_2,d_3,d_4)=(2,2,1)$ and
$(d_4,d_5,d_6)=(1,2,1)$. This gives the head of $D_{n_{0,2}}$, and the correction of
$D_{n_{0,4}}$: on colour $\ell_4-1+8\equiv m+1$ if $d_4=2$, and none if $d_4=1$ (head $121$).
The other entries are obtained in the same way.
\end{proof}

\subsection{Removing three rows}\label{sec:rows}
Let $m=\ell_2$. Equation~\eqref{eq:hstrip} and Lemma~\ref{lem:hinc} below use
only~\eqref{eq:tails}, and they hold for every integer $n\ge6912$ with $m=\ell_2(n)$; we
shall also apply Lemma~\ref{lem:hinc} to $n_{1,1}$. By
Section~\ref{sec:strips}, the first three rows, without the cornerless last point of row $0$
in heads $212$ and $221$, form a strip $S$ of type A or H with $m$ full layers and offset $1$;
the lanes are the rows, and the outside point of layer $a$ is $(a,3)$. By
Proposition~\ref{prop:strip}
\begin{equation}\label{eq:hstrip}
  \abs{Y\setminus Q_{0,3}}\ge m+1\qquad\text{for every cover $Y$ of $D_n$.}
\end{equation}

The next lemma compares $g(n)$ with $g(n_{0,3})$; it gives the last inequality in the chain
of Step~1 in Section~\ref{sec:overview}.

\begin{lemma}[Three-row increments]\label{lem:hinc}
Let $n\ge6912$ and $m=\ell_2(n)$. For every colour $c$ (recall that removing three rows
does not change colours):
\begin{enumerate}[label=(\alph*)]
\item heads $121$, $221$: $C_c(n)=C_c(n_{0,3})+m+2$;
\item head $122$: $C_c(n)=C_c(n_{0,3})+m+1+[c\equiv m+2]$;
\item head $212$: $C_c(n)=m+1+N_c(n_{0,3})$.
\end{enumerate}
In particular $g(n_{0,3})+m+1\le g(n)\le g(n_{0,3})+m+2$.
\end{lemma}

\begin{proof}
Let $V_c$ be the number of points of colour $c$ in rows $0,1,2$. For $a<m$ the points
$(a,0),(a,1),(a,2)$ have colours $a$, $a+2$, $a+1$, one of each. The remaining points are
$(a,0)$ with $m\le a<\ell_0$, of colour $a$, and $(a,1)$ with $m\le a<\ell_1$, of colour
$a+2$. The first two row lengths are $(\ell_0,\ell_1)=(m+3,m+2)$ in heads $121$ and $122$,
$(m+4,m+2)$ in head $221$, and $(m+3,m+1)$ in head $212$, so
\[
V_c=m+1+\begin{cases}
[c\equiv m]+[c\equiv m+2] & \text{heads } 121,\ 122,\\
2[c\equiv m]+[c\equiv m+2] & \text{head } 221,\\
{}[c\equiv m+2] & \text{head } 212.
\end{cases}
\]
Now $C_c(n)=V_c-\gamma_c(n)+C_c(n_{0,3})+\gamma_c(n_{0,3})$, and the corrections are read
off from Table~\ref{tab:corr}. This gives (a) and (b). In head $212$,
$V_c-\gamma_c(n)=m+1$ and $C_c(n)=V_c-\gamma_c(n)+N_c(n_{0,3})$, which is (c); here
the uncorrected count $N_c(n_{0,3})$ appears, so the correction of $D_{n_{0,3}}$ (whose head
may be $212$ by~\eqref{eq:tails}) is not needed, and its cell in Table~\ref{tab:corr} is
left blank. The last
statement follows from (a)--(c), since $g(n_{0,3})\le\min_cN_c(n_{0,3})\le g(n_{0,3})+1$.
\end{proof}

\begin{proposition}[Heads 121 and 221]\label{prop:lossless}
There is no failure with head $121$ or $221$.
\end{proposition}

\begin{proof}
Let $p_0=(m-2,3)$. By~\eqref{eq:tails}, $d_3=2$, and $\ell_3=m-1$ since $d_2=1$. In
$D_{n_{0,3}}$, which consists of rows $3,4,\dots$ of $D_n$, the point $p_0$ is the last point
of the bottom row, and the first drop is $2$. By Lemma~\ref{lem:upper}(b), $p_0$ is cornerless
there.

Let $Y$ be a cover of $D_n$. If $p_0\in Y$, then $R_{0,3}(Y)$ minus $p_0$ is still a cover,
so $\abs{R_{0,3}(Y)}\ge g(n_{0,3})+1$ by~\eqref{eq:IH}, and with~\eqref{eq:hstrip}
$\abs{Y}\ge g(n_{0,3})+m+2$. Suppose $p_0\notin Y$. If $\abs{Y\setminus Q_{0,3}}=m+1$, then
$\abs{Y\cap S}=m+1$ since $Y\cap S\subseteq Y\setminus Q_{0,3}$, so the strip (of type H) is at
equality, and by Proposition~\ref{prop:equality}
its word ends with $\Mt$. The letter before it is $\Lt$ or $\Mt$, so lane $2$, which is row
$2$, contains neither $(m-2,2)$ nor $(m-1,2)$, and the corner
$K(m-2,2)=\{(m-2,2),(m-1,2),p_0\}$ is not met, a contradiction. Hence
$\abs{Y\setminus Q_{0,3}}\ge m+2$, and again $\abs{Y}\ge g(n_{0,3})+m+2$.

In both cases $\abs{Y}\ge g(n_{0,3})+m+2=g(n)$ by Lemma~\ref{lem:hinc}(a).
\end{proof}

Hence a failure has head $212$ or $122$.

\begin{lemma}[Horizontal equality]\label{lem:hfail}
Let $Y$ be a failure. Then $\abs{Y}=g(n)-1$, $\abs{Y\setminus Q_{0,3}}=m+1$,
$\abs{R_{0,3}(Y)}=g(n_{0,3})$ and $g(n)=g(n_{0,3})+m+2$. In particular $R_{0,3}(Y)$ is a
minimum cover of $D_{n_{0,3}}$.
\end{lemma}

\begin{proof}
$g(n)-1\ge\abs{Y}\ge g(n_{0,3})+m+1\ge g(n)-1$ by~\eqref{eq:hstrip} and
Lemma~\ref{lem:hinc}.
\end{proof}

From now on let $Y$ be a failure, so that the strip of the first three rows is at
equality: since $Y\cap S\subseteq Y\setminus Q_{0,3}$ and
$\abs{Y\cap S}\ge m+1=\abs{Y\setminus Q_{0,3}}$, we have $Y\setminus Q_{0,3}=Y\cap S$; in
particular $Y$ does not contain the cornerless last point of row $0$ in head $212$. Let $w=w_0\cdots w_{m-1}$ be its word: $w_a$ is the normalized letter of
$Y\cap\{(a,0),(a,1),(a,2)\}$, where $\Lt,\Mt,\Rt$ stand for rows $0,1,2$. Let $X_b$ be
the number of points of $Y$ in row $b$. By Proposition~\ref{prop:equality} there are
$\kappa_0+\kappa_1=1$ with
\begin{equation}\label{eq:Xw}
  X_0=\#_\Lt(w)+\kappa_0,\quad X_1=\#_\Mt(w)+\kappa_1,\quad X_2=\#_\Rt(w),\quad
  X_0+X_1+X_2=m+1 .
\end{equation}
The outside lane is row $3$, of length $\ell_3=m-2$ in both heads, so
Lemma~\ref{lem:crossing} applies, and Lemma~\ref{lem:crossing}(b) reads
\begin{equation}\label{eq:Mforce}
  \#_\Mt(w)-f_\Mt(w)-\lambda_\Mt(w)\le X_3 .
\end{equation}

By the identity~\eqref{eq:id3} and $X_2=\#_\Rt(w)$, \eqref{eq:Mforce} can be written as
\begin{equation}\label{eq:Mforce2}
  X_3\ \ge\ X_2-1+e_{\Mt\Lt}(w)+e_{\Mt\Mt}(w)+f_\Lt(w).
\end{equation}
The next two lemmas are all the further input used in Sections~\ref{sec:212}
and~\ref{sec:122}. The first comes from the induction hypothesis applied after removing some
rows, the second from the bottom-colour inequality.

\begin{lemma}[Row budgets]\label{lem:rowbudget}
$X_0\le\Delta_{0,1}-1$, $X_2\ge m+2-\Delta_{0,2}$ and $X_3\le\Delta_{0,4}-m-2$.
\end{lemma}

\begin{proof}
Lemma~\ref{lem:restrict} with $Q_{0,1}$, $Q_{0,2}$, $Q_{0,4}$, together with
$\abs{Y}=g(n)-1$ and~\eqref{eq:cutDiff}, gives $\abs{Y\setminus Q_{0,y}}\le\Delta_{0,y}-1$.
The left sides are $X_0$, $X_0+X_1$ and $X_0+X_1+X_2+X_3$; now use $X_0+X_1+X_2=m+1$
from~\eqref{eq:Xw}.
\end{proof}

\begin{lemma}[Missing points in row 3]\label{lem:nocolour}
For every colour $c$, the number of points of colour $c$ in row $3$ that are not in $Y$ is at
least $\sigma_c(n)+1$, if the head is $212$, and at least
$\sigma_c(n)+1-[c\equiv m+2]$, if the head is $122$. In particular, $Y$ does not contain
every point of colour $c$ in row $3$, unless the head is $122$ and $c\equiv m+2$.
\end{lemma}

\begin{proof}
Row $3$ of $D_n$ is the bottom row of $D_{n_{0,3}}$, with the same colours; let $\mu_c$ be
the number of its points of colour $c$ not in $Y$. By Lemma~\ref{lem:hfail}, $R_{0,3}(Y)$ is
a cover of $D_{n_{0,3}}$ with $g(n_{0,3})=g(n)-m-2$ points, so Lemma~\ref{lem:bottom} gives
$\mu_c\ge N_c(n_{0,3})-g(n)+m+2$. For head $212$, Lemma~\ref{lem:hinc}(c) gives
$N_c(n_{0,3})=C_c(n)-m-1=g(n)+\sigma_c(n)-m-1$. For head $122$, $D_{n_{0,3}}$ has no
correction by Table~\ref{tab:corr}, and Lemma~\ref{lem:hinc}(b) gives
$N_c(n_{0,3})=C_c(n)-m-1-[c\equiv m+2]$.
\end{proof}

\subsection{Head 212}\label{sec:212}
In this subsection the head is $212$. Write $m=3q+s$ with $0\le s\le2$; the row lengths begin
$(m+3,m+1,m,m-2)$. As in Section~\ref{sec:diff}, $\theta_b(c)$ is the number of points of
colour $c$ in row $b$.

\begin{lemma}[Budget for head 212]\label{lem:212budget}
$X_3\le X_2-1$.
\end{lemma}

\begin{proof}
By Table~\ref{tab:corr} the corrections of $D_n$ and $D_{n_{0,2}}$ lie on the colours $m+2$
and $m$ of $D_n$, so
\[
B_c(0,2)=\theta_0(c)+\theta_1(c)+[c\equiv m]-[c\equiv m+2],
\]
where row $0$ consists of the points $(a,0)$, $a<m+3$, of colour $a$, and row $1$ of the
points $(a,1)$, $a<m+1$, of colour $a+2$. By the proof of Lemma~\ref{lem:hinc}(c) the first
three rows contribute $V_c-\gamma_c(n)=m+1$ to $B_c(0,4)$, so
$B_c(0,4)=m+1+\theta_3(c)+\gamma_{c-8}(n_{0,4})$, and by Table~\ref{tab:corr} the last term
is $[c\equiv m+1]$ or $0$. Row $3$ consists of the points $(a,3)$, $a<m-2$, of colour $a$.
Counting residues and using Lemma~\ref{lem:rowbudget} and
$\Delta_{0,y}\le\max_cB_c(0,y)$ gives
\begin{center}
\begin{tabular}{cccccc}
\toprule
$s$ & $(\theta_3(0),\theta_3(1),\theta_3(2))$ & $\max_cB_c(0,2)$ & $\max_cB_c(0,4)$ & $X_2\ge$ & $X_3\le$\\
\midrule
$0$ & $(q,q-1,q-1)$ & $2q+2$ & $m+1+q$ & $q$ & $q-1$\\
$1$ & $(q,q,q-1)$ & $2q+2$ & $m+1+q$ & $q+1$ & $q-1$\\
$2$ & $(q,q,q)$ & $2q+3$ & $\le m+2+q$ & $q+1$ & $q$\\
\bottomrule
\end{tabular}
\end{center}
(the term $[c\equiv m+1]$ falls on colour $1$, $2$, $0$ for $s=0,1,2$). In every row
$X_3\le X_2-1$.
\end{proof}

\begin{lemma}[Words for head 212]\label{lem:212words}
The word $w$ is a prefix of $\Rt\Lt\Mt\Rt\Lt\Mt\cdots$ or of $\Mt\Rt\Lt\Mt\Rt\Lt\cdots$.
\end{lemma}

\begin{proof}
By~\eqref{eq:Mforce2} and Lemma~\ref{lem:212budget}, $e_{\Mt\Lt}+e_{\Mt\Mt}+f_\Lt\le0$, so all
three vanish. By the grammar~\eqref{eq:grammar}, $\Lt$ can only be followed by $\Mt$ and $\Rt$
only by $\Lt$; and $\Mt$, which could be followed by $\Lt$, $\Mt$ or $\Rt$, can now only be
followed by $\Rt$. So $w$ runs through the cycle $\Rt\to\Lt\to\Mt\to\Rt$, and since
$f_\Lt=0$ it begins with $\Rt$ or $\Mt$.
\end{proof}

\begin{proposition}\label{prop:212}
There is no failure with head $212$.
\end{proposition}

\begin{proof}
Row $3$ has length $m-2\le m-1$, and the point $(a,3)$ has colour $a$. By
Lemmas~\ref{lem:212words} and~\ref{lem:periodic}, $Y$ contains every point of colour $1$ in
row $3$ if $w$ begins with $\Rt$, and every point of colour $2$ if $w$ begins with $\Mt$
(Figure~\ref{fig:strip}(b)). Both contradict Lemma~\ref{lem:nocolour}.
\end{proof}

\subsection{Head 122}\label{sec:122}
In this subsection the head is $122$. As for head $212$, the budgets first determine the word
(Lemma~\ref{lem:122counts}). The two extreme cases are again excluded by periodic forcing; the
intermediate cases need a budget for the fourth row (Lemma~\ref{lem:fourth}), and the
argument ends with a corner that $Y$ does not meet.

\begin{lemma}\label{lem:122counts}
$m=3q+1$ for some $q$, $(X_0,X_1,X_2)=(q+1,q+1,q)$, and $w=\beta^i\Mt\beta^j$ with
$i+j=q$.
\end{lemma}

\begin{proof}
By Table~\ref{tab:corr}, the corrections of $D_n$, $D_{n_{0,1}}$ and $D_{n_{0,2}}$ all lie
on colour $m$ of $D_n$, so they cancel in $B(0,1)$ and $B(0,2)$, which are therefore the
colour counts of row $0$ and of rows $0,1$. With $m=3q+s$ these are
\begin{center}
\begin{tabular}{ccc}
\toprule
$s$ & $B(0,1)$ & $B(0,2)$\\
\midrule
0 & $(q+1,q+1,q+1)$ & $(2q+2,2q+1,2q+2)$\\
1 & $(q+2,q+1,q+1)$ & $(2q+3,2q+2,2q+2)$\\
2 & $(q+2,q+2,q+1)$ & $(2q+3,2q+3,2q+3)$\\
\bottomrule
\end{tabular}
\end{center}
By Proposition~\ref{prop:equality} (type H), $(\kappa_0,\kappa_1)=(1,0)$ and $w$
ends with $\Mt$; so $\lambda_\Rt=0$, and~\eqref{eq:id1} gives
$X_2=\#_\Rt\le\#_\Lt=X_0-1$. By Lemma~\ref{lem:rowbudget}: for $s=0$, $X_0\le q$ and
$X_2\ge q$; for $s=2$, $X_0\le q+1$ and $X_2\ge q+1$; both are impossible. For $s=1$,
$X_0\le q+1$ and $X_2\ge q$ force $(X_0,X_1,X_2)=(q+1,q+1,q)$, so
$(\#_\Lt,\#_\Mt,\#_\Rt)=(q,q+1,q)$. The last sentence of Lemma~\ref{lem:blocks} gives the
form of $w$.
\end{proof}

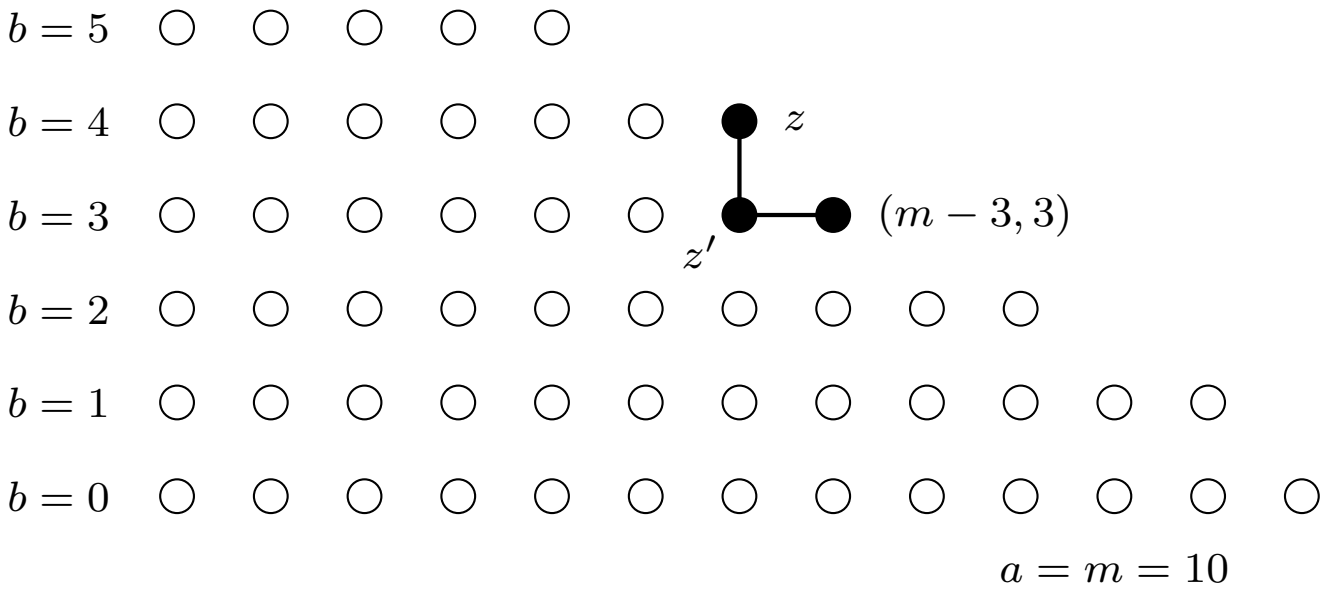
\begin{figure}[t]
\centering
\begin{tikzpicture}[scale=0.62]
  \foreach \b/\len in {0/13,1/12,2/10,3/8,4/7,5/5}{
    \foreach \a in {1,...,\len}{\pgfmathtruncatemacro{\aa}{\a-1}\draw (\aa,\b) circle (0.18);}}
  \draw[thick] (6,3)--(7,3); \draw[thick] (6,3)--(6,4);
  \fill (6,3) circle (0.18); \fill (7,3) circle (0.18); \fill (6,4) circle (0.18);
  \node[font=\scriptsize,anchor=north east,inner sep=1pt] at (5.85,2.85) {$z'$};
  \node[font=\scriptsize,anchor=west] at (7.25,3) {$(m-3,3)$};
  \node[font=\scriptsize,anchor=west] at (6.25,4) {$z$};
  \foreach \b in {0,...,5}{\node[font=\scriptsize,anchor=east] at (-0.5,\b) {$b=\b$};}
  \node[font=\scriptsize,anchor=north] at (10,-0.4) {$a=m=10$};
\end{tikzpicture}
\caption{Head $122$ with $m=10$: rows of lengths $(13,12,10,8,7,5)$. The only corner
containing $z=(m-4,4)$ is $K(m-4,3)=\{z',(m-3,3),z\}$, drawn in bold. In $D_{n_{1,4}}$,
formed by the points with $a\ge1$ and $b\ge4$, the point $z$ is the last point of the bottom
row, which is two points longer than the next row; so $z$ is cornerless there.}
\label{fig:122}
\end{figure}

From now on $m=3q+1$, and by~\eqref{eq:tails} the row lengths begin
$(m+3,m+2,m,m-2,m-3,m-5)$; see Figure~\ref{fig:122}.

To exclude the words $\beta^i\Mt\beta^j$ with $0<i<q$ we need an upper bound for $X_3$.
It is obtained by cutting off the first row and the first column, and this requires
information on the first column, which we get by cutting off three columns. The following
proposition holds for every failure, whatever its head.

\begin{proposition}[Three columns]\label{prop:vertical}
Let $Y$ be a failure. Then $\sigma_0(n)=0$. Moreover, writing $h_0=k+1$ as
in~\eqref{eq:vshapes}, we have $k\not\equiv2\pmod 3$, the first column contains exactly
$\lfloor k/3\rfloor$ points of $Y$, $(0,0)\notin Y$, $(0,3)\notin Y$, and exactly one of
$(0,1),(0,2)$ lies in $Y$.
\end{proposition}

\begin{proof}
The plan is the same as for rows: we show that the strip of the first three columns is
at equality, use the column budgets to determine the numbers of points in each column,
and read off the word.

\emph{Step 1: the strip.} Let $(h_0,h_1,h_2)$ be as in~\eqref{eq:vshapes}. The first three
columns form a strip with lanes $=$ columns, of type A ($m=k-1$, $o=1$) or B, C ($m=k$,
$o=0$). By Proposition~\ref{prop:strip}, $\abs{Y\setminus Q_{3,0}}\ge k$. In each layer
$b<h_2$ the points $(0,b),(1,b),(2,b)$ have distinct colours, so $B_c(3,0)$ is $h_2$ plus
the number of cap points of colour $c$. The cap is $\{(0,k-1),(1,k-1),(0,k)\}$ in type A,
with the three colours $2k-2,2k-1,2k$; it is $\{(0,k)\}$ in type B and $\{(0,k),(1,k)\}$
in type C. Hence $B_c(3,0)=k$ for every $c$ in type A, and $B_c(3,0)\in\{k,k+1\}$ in
types B and C. Since the slacks are non-negative and one of them vanishes,
\eqref{eq:cutDiff} gives $\Delta_{3,0}\in\{k,k+1\}$, with value $k$ in type A. By
Lemma~\ref{lem:restrict} and~\eqref{eq:IH},
\[
  g(n)>\abs{Y}=\abs{R_{3,0}(Y)}+\abs{Y\setminus Q_{3,0}}\ge g(n_{3,0})+k\ge g(n)-1 .
\]
Hence the type is B or C, $\Delta_{3,0}=k+1$, and $\abs{Y\setminus Q_{3,0}}=k$.

\emph{Step 2: the word.} The strip is at equality, so Proposition~\ref{prop:equality}
applies with $\kappa_0=\kappa_1=0$. Let $w$ be its word, of length $k$, and let
$\xi_0,\xi_1,\xi_2$ be the numbers of points of $Y$ in columns $0,1,2$. Then
$(\xi_0,\xi_1,\xi_2)=(\#_\Lt,\#_\Mt,\#_\Rt)(w)$ and $\xi_0+\xi_1+\xi_2=k$. The last letter is
not $\Rt$, so~\eqref{eq:id1} gives $\xi_2\le\xi_0$.

\emph{Step 3: budgets.} By Lemma~\ref{lem:restrict} with $x=1$ and $x=2$,
\[
  \xi_0\le \abs{Y}-g(n_{1,0})=\Delta_{1,0}-1,\qquad \xi_0+\xi_1\le\Delta_{2,0}-1,\ \text{ i.e. }\
  \xi_2\ge k-\Delta_{2,0}+1 .
\]
Write $k=3q'+s'$ with $0\le s'\le2$. The colour counts of the first one and two columns are
obtained by counting $b\le h_x-1$ in residue classes (the point $(x,b)$ has colour
$x+2b$), and $\Delta_{x,0}\le\max_cB_c(x,0)$:
\begin{center}
\begin{tabular}{ccccc}
\toprule
type & $s'$ & $B(1,0)$ & $B(2,0)$ & $\max B(1,0)+\max B(2,0)$\\
\midrule
B & 0 & $(q'+1,q',q')$ & $(2q'+1,2q',2q')$ & $k+2$\\
B & 1 & $(q'+1,q',q'+1)$ & $(2q'+1,2q'+1,2q'+1)$ & $k+1$\\
B & 2 & $(q'+1,q'+1,q'+1)$ & $(2q'+2,2q'+2,2q'+1)$ & $k+1$\\
C & 0 & $(q'+1,q',q')$ & $(2q'+1,2q'+1,2q')$ & $k+2$\\
C & 1 & $(q'+1,q',q'+1)$ & $(2q'+2,2q'+1,2q'+1)$ & $k+2$\\
C & 2 & $(q'+1,q'+1,q'+1)$ & $(2q'+2,2q'+2,2q'+2)$ & $k+1$\\
\bottomrule
\end{tabular}
\end{center}
In the rows B1, B2 and C2 we get $\Delta_{1,0}+\Delta_{2,0}\le k+1$, hence
$\xi_2\ge k-\Delta_{2,0}+1\ge\Delta_{1,0}>\xi_0$, contradicting $\xi_2\le\xi_0$. In the rows B0 and
C0, $\xi_0\le q'$ and $\xi_2\ge q'$, so $\xi_0=\xi_1=\xi_2=q'$, and $\xi_0\le\Delta_{1,0}-1$ forces
$\Delta_{1,0}=q'+1$; this maximum is attained only by colour $0$, so $\sigma_0=0$. In the row
C1, $\xi_0\le q'$ and $\xi_2\ge q'$ give $\xi_0=\xi_2=q'$, $\xi_1=q'+1$ and $\Delta_{2,0}=2q'+2$,
again only possible with $\sigma_0=0$. In all surviving cases $s'\in\{0,1\}$ and
$\xi_0=q'=\lfloor k/3\rfloor$.

\emph{Step 4: the trace on the first column.} We have $\xi_0=\xi_2$ and
$\lambda_\Rt(w)=0$, so the hypothesis of the word lemma (Lemma~\ref{lem:blocks}) holds and
$e_{\Mt\Lt}(w)=f_\Lt(w)=0$. By Lemma~\ref{lem:literal}, every layer of the strip contains
exactly one point of $Y$, and $w$ records it literally.

By Lemma~\ref{lem:blocks}, $w=uv$, where $u$ consists of $r$ blocks $\Rt\Lt\Mt$ and $\alpha$
single letters $\Mt$, and $v\in\{\varnothing,\Rt\Lt\}$ since $\#_\Lt=\#_\Rt$. In the rows B0
and C0, $\#_\Mt=\#_\Lt$, so $\alpha=[v=\Rt\Lt]\le1$; in the row C1, $w$ ends with $\Mt$ (type
C), so $v=\varnothing$ and $\alpha=\#_\Mt-\#_\Lt=1$. In every case $u$ contains at most one
single $\Mt$. Since $n>55296\ge3^9$, we have $h_0\ge10$ and $k\ge9$, so $u$ has at least
$7$ letters and contains at least two blocks. If $u$ begins with a block, $w$ begins with
$\Rt\Lt\Mt$ followed by $\Rt$ or $\Mt$; if $u$ begins with the single $\Mt$, a block follows
and $w$ begins with $\Mt\Rt\Lt\Mt$. As the letter $\Lt$ means column $0$, this is the claimed
trace on the first column; its number of points $\xi_0=\lfloor k/3\rfloor$ was found in
Step~3.
\end{proof}

\begin{lemma}[Fourth-row budget]\label{lem:fourth}
Let $z=(m-4,4)$, and let $[z\in Y]$ be $1$ if $z\in Y$ and $0$ otherwise. Then
$X_3+[z\in Y]\le q$.
\end{lemma}

\begin{proof}
We compare the restrictions of $Y$ to $Q_{1,1}$ and to $Q_{1,4}$.

\emph{The size of $R_{1,1}(Y)$.} Let $k$ be as in Proposition~\ref{prop:vertical}, so that
column $0$ contains $\lfloor k/3\rfloor$ points of $Y$ and $(0,0)\notin Y$. Row $0$
contains $X_0=q+1$ points. Hence
\[
  \abs{Y}=\abs{R_{1,1}(Y)}+\lfloor k/3\rfloor+q+1 .
\]
By Table~\ref{tab:corr}, $D_{n_{1,1}}$ has head $221$ and its correction lies on colour
$m$, like that of $D_n$; and $\pi_{1,1}$ preserves colours. Therefore
$C_c(n)=C_c(n_{1,1})+\zeta_c$, where $\zeta_c$ is the number of points of colour $c$ in
row $0$ and column $0$ together, counted once. Row $0$ has $m+3=3q+4$ points, with colour
counts $(q+2,q+1,q+1)$. Column $0$ consists of the points $(0,b)$, $b\le k$, of colour
$2b$, with colour counts $(q'+1,q',q')$ if $k=3q'$ and $(q'+1,q',q'+1)$ if $k=3q'+1$; and
$(0,0)$ has colour $0$. Hence $\zeta_0=\lfloor k/3\rfloor+q+2$,
$\zeta_1=\lfloor k/3\rfloor+q+1$ and $\zeta_2\le\lfloor k/3\rfloor+q+2$ (here
$k\not\equiv2$ is used). Since $\sigma_0(n)=0$,~\eqref{eq:minmax} gives
$g(n)-g(n_{1,1})=\lfloor k/3\rfloor+q+2$. With $\abs{Y}=g(n)-1$ this yields
\[
  \abs{R_{1,1}(Y)}=g(n_{1,1}).
\]

\emph{The size of $R_{1,4}(Y)$.} The first two rows of $D_{n_{1,4}}$ are rows $4$ and $5$
of $D_n$ without column $0$, of lengths $\ell_4-1=m-4$ and $\ell_5-1=m-6$. The point $z$
corresponds to its point $(m-5,0)$, the last point of the bottom row, and the first drop is
$2$; by Lemma~\ref{lem:upper}(b), $z$ is cornerless in $D_{n_{1,4}}$
(Figure~\ref{fig:122}). So if $z\in Y$, removing it from $R_{1,4}(Y)$ still leaves a cover.
By~\eqref{eq:IH},
\[
  \abs{R_{1,4}(Y)}\ge g(n_{1,4})+[z\in Y].
\]

\emph{Comparison.} $R_{1,1}(Y)$ consists of the points of $Y$ with $a\ge1$ in rows
$1,2,3$, together with $R_{1,4}(Y)$. Rows $1$ and $2$ contain $X_1+X_2=2q+1$ points of $Y$
(Lemma~\ref{lem:122counts}), exactly one of them in column $0$; the $X_3$ points of row $3$
all have $a\ge1$, since $(0,3)\notin Y$ (Proposition~\ref{prop:vertical}). Hence
\[
  g(n_{1,1})=2q+X_3+\abs{R_{1,4}(Y)}\ge 2q+X_3+g(n_{1,4})+[z\in Y].
\]
Finally, Lemma~\ref{lem:hinc}(a) applied to $n_{1,1}$ (head $221$,
$\ell_2(n_{1,1})=\ell_3-1=m-3$, $(n_{1,1})_{0,3}=n_{1,4}$) gives
$g(n_{1,1})-g(n_{1,4})=m-1=3q$, and the claim follows.
\end{proof}

\begin{proposition}\label{prop:122}
There is no failure with head $122$.
\end{proposition}

\begin{proof}
By Lemma~\ref{lem:122counts}, $w=\beta^i\Mt\beta^j$ with $i+j=q$. Row $3$ has length
$m-2=3q-1$, and $m+2\equiv0$, so Lemma~\ref{lem:nocolour} applies to the colours $1$
and $2$.

If $i=0$, then $w=\Mt\beta^q$, whose first $3q$ letters form a prefix of
$\Mt\Rt\Lt\Mt\Rt\Lt\cdots$; by Lemma~\ref{lem:periodic}(b), $Y$ contains every point of
colour $2$ in row $3$. If $j=0$, then $w=\beta^q\Mt$, whose first $3q$ letters are
$\beta^q$; by Lemma~\ref{lem:periodic}(a), $Y$ contains every point of colour $1$ in row
$3$. Both contradict Lemma~\ref{lem:nocolour}.

Let $0<i<q$. Then $w$ begins with $\Rt$ and ends with $\Rt\Lt\Mt$, so $f_\Mt=0$,
$\lambda_\Mt=1$, and~\eqref{eq:Mforce} gives $X_3\ge\#_\Mt-f_\Mt-\lambda_\Mt=q$. By
Lemma~\ref{lem:fourth}, $X_3=q$ and $z=(m-4,4)\notin Y$. Thus
Lemma~\ref{lem:crossing}(b) holds with equality, and every point $(a,3)\in Y$ has
$w_{a+1}=\Mt$. Since $w_{m-3}=\Rt$ and $w_{m-2}=\Lt$, we have $(m-4,3)\notin Y$ and
$(m-3,3)\notin Y$. But $\ell_3=m-2$ and $\ell_4=m-3$, so
$K(m-4,3)=\{(m-4,3),(m-3,3),(m-4,4)\}$ is a corner of $D_n$, and $Y$ does not meet it, a
contradiction.
\end{proof}

\subsection{Conclusion of the induction step}

\begin{theorem}\label{thm:step}
Let $n>55296$ and assume~\eqref{eq:IH}. Then $\tau(n)=g(n)$.
\end{theorem}

\begin{proof}
The upper bound is Lemma~\ref{lem:upper}. Suppose there is a failure $Y$. By Corollary~\ref{cor:heads} the head of $D_n$ is $121$, $122$,
$212$ or $221$. Heads $121$ and $221$ are excluded by Proposition~\ref{prop:lossless},
head $212$ by Proposition~\ref{prop:212}, and head $122$ by Proposition~\ref{prop:122}.
\end{proof}

\section{The finite base}\label{sec:base}

\begin{proposition}\label{prop:base}
$\tau(n)=g(n)$ for every integer $256\le n\le55296$.
\end{proposition}

There are $65$ $3$-smooth numbers in $[256,55296]$, and $D_n$ is constant between
consecutive ones. Hence it suffices to treat these $65$ thresholds. The upper bound holds for all $n$
(Lemma~\ref{lem:upper}). For the lower bound we use a dual certificate for a
column-by-column dynamic program.

\subsection{Column certificates}
Let $W=\ell_0$ be the number of columns of $D_n$. A cover $Y$ determines its column masks
$Z_a=\{b: (a,b)\in Y\}\subseteq\{0,\dots,h_a-1\}$. Every corner $K(a,b)$ has its points in
two adjacent columns $a,a+1$. It is a corner of $D_n$ if and only if $b<h_{a+1}$ and
$b+1<h_a$; call such $b$ \emph{admissible} for $a$. The pair $(Z_a,Z_{a+1})$ is
\emph{compatible} if for every admissible $b$ we have $b\in Z_a$, $b+1\in Z_a$ or
$b\in Z_{a+1}$. Thus $Y$ is a
cover if and only if all consecutive pairs of its masks are compatible.

\begin{definition}
A \emph{certificate} for the bound $\Lambda$ consists of functions $\Pi_a$, $0\le a<W$, from
masks of column $a$ to $\N$, such that
\begin{gather*}
  \Pi_0(Z)\le\abs{Z},\qquad \Pi_{W-1}(Z)\ge\Lambda\quad\text{for all } Z,\\
  \Pi_{a+1}(Z')\le \Pi_a(Z)+\abs{Z'}\quad\text{for all compatible } (Z,Z').
\end{gather*}
\end{definition}

\begin{lemma}\label{lem:cert}
If a certificate for $\Lambda$ exists, then every cover of $D_n$ has at least $\Lambda$ points.
\end{lemma}

\begin{proof}
By induction on $a$, $\Pi_a(Z_a)\le\abs{Y\cap\{\text{columns}\le a\}}$.
\end{proof}

The optimal values of the dynamic program (the least number of points of a compatible
sequence of masks of columns $0,\dots,a$ ending in a given mask) form a certificate for
$\Lambda=\tau(n)$. Conversely, checking a certificate requires no optimization. We computed
certificates for $\Lambda=g(n)$ at all $65$ thresholds with a short program. The largest
board, $n=55296$, has $92$ points and first column of height $10$; in total the
certificates have $86418$ entries, and they involve $10050860$ compatible transitions.

\begin{example}\label{ex:dp24}
Let $n=24$ (the staircase $D_{24}$ of Figure~\ref{fig:decomp}). The column heights are
$(3,3,2,2,1)$; the admissible $b$ are $0,1$ for columns $0$ and $1$, and $0$ for columns $2$
and $3$. For instance, $\Pi_1(\emptyset)=1$ for the optimal values: if column $1$ is empty,
the corners $K(0,0)$ and $K(0,1)$ force column $0$ to contain one of $0,1$ and one of $1,2$,
and the cheapest choice is $\{1\}$. The optimal values in the last column are
$\Pi_4(\emptyset)=3$ and $\Pi_4(\{0\})=4$, so they form a certificate for $\Lambda=3$, and
$\tau(24)\ge3$.
\end{example}

\subsection{Checking in the Lean kernel}
To avoid enumerating all compatible pairs, the transition condition is checked in the following
form. For a mask $Z$ of column $a$ let $\operatorname{req}(Z)$ be the set of admissible $b$
with $b\notin Z$ and $b+1\notin Z$. Then $(Z,Z')$ is compatible if and only if
$Z'\supseteq\operatorname{req}(Z)$. Put $\Theta(Z')=\Pi_{a+1}(Z')-\abs{Z'}\in\mathbb{Z}$. If
\[
  \Theta(\operatorname{req}(Z))\le \Pi_a(Z)\ \text{ for all } Z,\quad\text{and}\quad
  \Theta(Z'\cup\{b\})\le \Theta(Z')\ \text{ for all } Z',b,
\]
then $\Pi_{a+1}(Z')\le \Pi_a(Z)+\abs{Z'}$ for every compatible pair. These conditions are
Boolean functions of the tables $\Pi_a$; their soundness is proved in Lean, and they are
evaluated by the kernel (\lean{decide +kernel}); no compiled certificate checker and no
external solver is relied on. The script that transcribes the certificate quotes each table
verbatim, as a string from which a term elaborator builds the Lean term for $\Pi_a$ (a binary
decision tree on the cells of $Z$). Since the statement proved does not mention the
tables, a fault in this step could make a check fail, or produce some other table that passes
all checks, but it cannot bypass the kernel-checked conditions. The
certificate file, the program that produced it, an independent checker, and the transcription
script are in the repository.

\section{Proofs of the main results}\label{sec:main}

\begin{lemma}\label{lem:small}
For integers $0\le n<256$, both $\tau(n)$ and $g(n)$ equal the number of elements of the set
$\{3,9,18,27,54,81,108,192,243\}$ that are at most $n$.
\end{lemma}

\begin{proof}
Both functions change only at the $3$-smooth numbers, and there are $27$ of them below $256$.
For $g$ the claim is a direct evaluation of~\eqref{eq:g} at each of them. For $\tau$, the upper
bound $\tau\le g$ is Lemma~\ref{lem:upper}. Since $\tau$ is non-decreasing, for the lower
bound it suffices to show $\tau(v)\ge j$ when $v$ is the $j$th element of the set. For each
such $v$, Table~\ref{tab:small} gives positive integer weights $w_K$ on some corners $K$ of
$D_v$ and an integer $\omega$ such that every point of $D_v$ lies in corners of total weight
at most $\omega$. If $Y$ is a cover of $D_v$, every corner contains a point of $Y$, so
\[
  \sum_K w_K\ \le\ \sum_{p\in Y}\ \sum_{K\ni p}w_K\ \le\ \omega\abs{Y}.
\]
In every row of the table $\sum_Kw_K>\omega(j-1)$, hence $\abs{Y}\ge j$.
\end{proof}

{\small
\renewcommand{\arraystretch}{1.15}
\begin{longtable}{@{}rrrrp{0.66\textwidth}@{}}
\caption{Weighted corner packings for Lemma~\ref{lem:small}. The entry $(a,b)^w$ means
weight $w$ on the corner $K(a,b)$ (weight $1$ if no exponent is shown).}\label{tab:small}\\
\toprule
$v$ & $j$ & $\omega$ & $\sum w_K$ & corners and weights\\
\midrule \endfirsthead
\toprule
$v$ & $j$ & $\omega$ & $\sum w_K$ & corners and weights\\
\midrule \endhead
\bottomrule \endfoot
$3$ & $1$ & $1$ & $1$ & $(0,0)$\\
$9$ & $2$ & $2$ & $3$ & $(0,0)$, $(0,1)$, $(1,0)$\\
$18$ & $3$ & $3$ & $7$ & $(0,0)^{2}$, $(0,1)$, $(1,0)$, $(1,1)$, $(2,0)^{2}$\\
$27$ & $4$ & $3$ & $10$ & $(0,0)^{2}$, $(0,1)$, $(0,2)^{2}$, $(1,0)$, $(1,1)$, $(2,0)^{2}$, $(3,0)$\\
$54$ & $5$ & $2$ & $9$ & $(0,0)$, $(0,1)$, $(0,2)$, $(1,0)$, $(1,2)$, $(2,0)$, $(2,1)$, $(4,0)^{2}$\\
$81$ & $6$ & $4$ & $21$ & $(0,0)^{2}$, $(0,1)^{2}$, $(0,2)^{2}$, $(0,3)^{2}$, $(1,0)^{2}$, $(1,2)^{2}$, $(2,0)^{2}$, $(2,1)^{2}$, $(3,0)$, $(3,1)$, $(4,0)^{3}$\\
$108$ & $7$ & $8$ & $49$ & $(0,0)^{5}$, $(0,1)^{3}$, $(0,2)^{3}$, $(0,3)^{5}$, $(1,0)^{3}$, $(1,1)^{2}$, $(1,2)^{3}$, $(2,0)^{5}$, $(2,1)$, $(2,2)^{4}$, $(3,0)^{3}$, $(3,1)^{4}$, $(4,0)^{4}$, $(5,0)^{4}$\\
$192$ & $8$ & $8$ & $57$ & $(0,0)^{5}$, $(0,1)^{3}$, $(0,2)^{5}$, $(0,3)^{3}$, $(1,0)^{3}$, $(1,1)^{2}$, $(1,2)$, $(1,3)^{4}$, $(2,0)^{3}$, $(2,1)^{3}$, $(2,2)^{4}$, $(3,0)^{5}$, $(4,1)^{8}$, $(6,0)^{8}$\\
$243$ & $9$ & $10$ & $81$ & $(0,0)^{6}$, $(0,1)^{4}$, $(0,2)^{6}$, $(0,3)^{4}$, $(0,4)^{6}$, $(1,0)^{4}$, $(1,1)^{2}$, $(1,2)^{2}$, $(1,3)^{4}$, $(2,0)^{5}$, $(2,1)^{3}$, $(2,2)^{5}$, $(3,0)^{5}$, $(3,2)^{5}$, $(4,0)^{5}$, $(4,1)^{5}$, $(5,0)^{5}$, $(6,0)^{5}$\\
\end{longtable}
}

\begin{proof}[Proof of Theorem~\ref{thm:G1}]
Since $D_t=D_{\lfloor t\rfloor}$ and $g(t)=g(\lfloor t\rfloor)$, it suffices to prove
$\tau(n)=g(n)$ for integers $n\ge0$. We use strong induction on $n$. For $n<256$ this is
Lemma~\ref{lem:small}, for $256\le n\le55296$ it is Proposition~\ref{prop:base}, and for
$n>55296$ it is Theorem~\ref{thm:step}, whose hypothesis~\eqref{eq:IH} is the induction
hypothesis.
\end{proof}

\begin{proof}[Proof of Theorem~\ref{thm:limit}]
Combine Theorem~\ref{thm:G1} with Proposition~\ref{prop:gsw}.
\end{proof}

\begin{remark}\label{rem:small}
The values given by Theorem~\ref{thm:G1} agree with \cite[Table~1]{GSW} ($k\le36$) and
\cite[Table~2]{CEG} ($k\le25$) with two exceptions (the entry $f(k)$ is $k-\tau(v_k)$ in \cite{GSW} and $\tau(v_k)$ in
\cite{CEG}): in \cite[Table~1]{GSW}, $f(30)=20$ should
be $21$ ($v_{30}=324$, $\tau(324)=9$; accordingly the value $31$ in \cite[(13)]{GSW} should be
$30$), and in \cite[Table~2]{CEG}, $f(24)=8$ should be $7$ (see the end of this section). The
guess of \cite{GSW} discussed in the introduction fails for $688$ of the $3334$ values
$k\le5000$ with $k\not\equiv0\pmod3$; in each of these cases $\tau(v_k)$ is one less than
the guess. For all $k\le5000$ we have $-2\le\tau(v_k)-k/3\le0$.
\end{remark}

\medskip\noindent\textbf{The numerical value.} Truncate the series of
Theorem~\ref{thm:limit} at $V$. Since $0\le g(v)-g(v-1)\le1$, the
tail is at most $\sum_{v>V}1/v$ over $3$-smooth $v$, which is at most
$\bigl(2(\log_3V+1)+3\bigr)/V$. Indeed, for each $b$ with $3^b\le V$ the terms with
$2^a3^b>V$ contribute less than $2/V$, and the terms with $3^b>V$ contribute at most
$\sum_{3^b>V}2\cdot3^{-b}\le 3/V$. Each term is computed exactly from the row lengths of
$D_v$ and $D_{v-1}$. With $V=10^{75}$ ($19786$ terms) the tail is below $4\cdot10^{-73}$,
and we obtain
\[
  \rho=0.800965755006558989090420326388082413224724989110284587819190456\ldots
\]
The script \lean{scripts/numerics.py} of the repository computes the partial sum exactly,
certifies these digits, and reproduces the other numbers of this section.
Computing $\tau$ directly by dynamic programming for all $t\le 20000$ agrees with the
formula. These computations are not formalized.

\medskip\noindent\textbf{Comparison with \cite{CEG}.} In this paragraph we use the notation
of~\cite{CEG}, whose $\sigma$ and $f$ are unrelated to the slacks $\sigma_c$ and the
indicators $f_X$ above. Chung, Erd\H{o}s and Graham write
$\sigma(1,2,3)$ for the density of a smallest set meeting every triple, so
$\sigma(1,2,3)=1-\rho=0.19903424499\ldots$, and $f(k)=\tau(v_k)$ for the $k$th
$3$-smooth number $v_k$. Their Theorem~3 asserts $\sigma(1,2,3)>0.1990389$, that is,
$\rho<0.8009611$; by the value above this is false. The bound is derived there from
their inequality~(5) with $M=50$; with the correct values of $f(k)$ for $k\le50$ that
inequality gives only $\sigma(1,2,3)>0.19846$. Their Table~2 also lists $f(24)=8$,
whereas $f(24)=\tau(162)=7$. Finally, under the assumption that their upper bound
$g_{\mathrm{CEG}}(k)$ equals $f(k)$ for all $k$ they state $\sigma(1,2,3)=0.199680516\ldots$; with
$g_{\mathrm{CEG}}$ as defined there the series sums to $0.19906357\ldots$, and with the true values (which
differ from $g_{\mathrm{CEG}}$ first at $k=45$, $v_{45}=1536$) to $1-\rho$.

\section{The formalization}\label{sec:lean}
The repository \repo\ contains a Lean~4 \cite{Lean} project built on Mathlib \cite{Mathlib}
(toolchain \lean{leanprover/lean4:v4.29.0-rc6}, Mathlib revision \lean{921b8d39}); this paper refers to its release \lean{v1.0}
(commit \lean{4e5caec}). The library
\lean{G1} proves Theorem~\ref{thm:G1} for $t\ge256$ as \lean{Erdos168G1.g1\_real}: the finite
base of Section~\ref{sec:base} and the induction step of Section~\ref{sec:lower}. The library
\lean{Erdos168} contains the reduction of Section~\ref{sec:reduction}, Lemma~\ref{lem:small},
Theorem~\ref{thm:G1} for all $t$, and the final theorem. The formalization follows the proofs
of this paper: every lemma, proposition, corollary and theorem of
Sections~\ref{sec:reduction}--\ref{sec:main} has a counterpart, and the README of the repository lists, for each of them, the Lean declarations
that prove it, together with the commands that rebuild the project from source; against a
prebuilt Mathlib, a serial build of the whole project from source takes about $260$ seconds of
processor time. The finite
case analyses on masks (Lemmas~\ref{lem:charge} and~\ref{lem:caps}, and the last letters in
Proposition~\ref{prop:equality}) are checked by evaluation in the kernel rather than written
out case by case. In the strip of the first three rows, the cornerless last point of row $0$
is removed from the board in heads $212$ and $221$, as in Section~\ref{sec:strips}, so that
only the four cap types A, B, C, H occur.

\subsection{The statement}
The final theorem is
\begin{verbatim}
theorem Erdos168.erdos168_part_i :
    Tendsto (fun N : Nat => (F N / N : Real)) atTop
      (nhds (1 - (1/3 : Real) * tsum (fun p : Point =>
        ((g1val (weight p) : Real) - g1val (weight p - 1))
          / weight p)))
\end{verbatim}
(we write \lean{Nat}, \lean{Real} and \lean{tsum} for the symbols $\N$, $\R$ and
$\sum'$ of the source).
Here \lean{F} (together with the auxiliary definitions \lean{NonTernary} and
\lean{IntervalNonTernarySets}) is copied verbatim from the file
\lean{ErdosProblems/168.lean} of the formal-conjectures project \cite{FC}, \lean{weight (a,b) = 2\^{}a * 3\^{}b}, and
\lean{g1val n} is $g(n)=\min_c(N_c(n)-\gamma_c(n))$, written with the definitions
of~\eqref{eq:gamma} and~\eqref{eq:g}. All of these are elementary definitions with
computable values. A reader who wishes to check that the theorem says what we claim needs
to read only these definitions (about $75$ lines at the top of
\lean{Erdos168/PartI.lean}) and the statement above. Theorem~\ref{thm:G1} itself is
\lean{Erdos168.minimum\_corner\_cover\_real\_all}: for every real $t$, a cover of $D_t$
with $g(t)$ points exists, and every cover has at least $g(t)$ points.

\subsection{How the pieces fit}
The reduction (Section~\ref{sec:reduction}) and the final assembly were formalized
independently of \lean{G1}, under the hypothesis
\lean{hG1 : $\forall$ m, 256 $\le$ m $\to$ tau m = g1val m}, where \lean{tau} is defined
by \lean{sInf} over covers; below $256$, Lemma~\ref{lem:small} gives \lean{tau n = g1val n}
directly. The file \lean{Erdos168/Bridge.lean} checks by \lean{rfl}
that the two developments use literally the same staircase, covers and formula. It then
discharges the hypothesis from \lean{Erdos168G1.g1\_integer}, which states that a cover
with $g(n)$ points exists and that every cover has at least $g(n)$ points.

\subsection{Trusted base}
The command \lean{\#print axioms} applied to \lean{Erdos168.erdos168\_part\_i} reports
only \lean{propext},
\lean{Classical.choice} and \lean{Quot.sound}. The sources contain no \lean{sorry}, no
\lean{axiom} declaration, and no use of \lean{native\_decide}, \lean{implemented\_by} or
\lean{extern}. Finite checks use \lean{decide} or \lean{decide +kernel}, which are
evaluated by the kernel. Besides these three axioms one trusts, as for any Lean proof, the
kernel, the toolchain and the Mathlib sources; no compiled checker and no external solver is
used.

\section{Concluding remarks}\label{sec:remarks}

\begin{enumerate}[label=\arabic*.,leftmargin=*]
\item All restrictions in the proof are taken from one failing cover $Y$; we never
compare restrictions of different covers, and no extremal choice of $Y$ is needed. The
combination that makes the argument close is the rigidity of width-three strips at equality
(Section~\ref{sec:strips}) together with the bottom-colour inequality
(Lemma~\ref{lem:bottom}), applied to the restriction above the strip.

\item Theorem~\ref{thm:G1} describes the optimum but not all optimal covers. The second
correction in~\eqref{eq:gamma} is an exchange of three points for two near the end of the
first three rows. It is natural to ask whether the minimum covers have a similarly explicit
description, and whether the method extends to other triples $\{n,an,bn\}$ treated by
Graham, Spencer and Witsenhausen.

\item The second question of Problem~168 asks whether $\rho$ is irrational. By
Lemma~\ref{lem:tau-basic} and Theorem~\ref{thm:G1}, the increments $g(v)-g(v-1)$ in
Theorem~\ref{thm:limit} form a $0$--$1$ sequence, determined by the row lengths
$\ell_b(t)=\lfloor\log_2t-b\log_23\rfloor+1$, that is, by the positions of the numbers
$\{b\log_23\}$ relative to $\{\log_2 t\}$. We do not know whether this forces $\rho$ to be
irrational.
\end{enumerate}

\section*{Use of computers and AI}
The proof of Theorem~\ref{thm:G1} and the Lean formalization were developed with
substantial assistance from AI systems (large language models used as coding and
reasoning assistants), under the supervision of the authors. The authors checked the
arguments. The Lean development checks Theorems~\ref{thm:G1} and~\ref{thm:limit},
following the proofs of this paper (Section~\ref{sec:lean}). The numerical value of $\rho$ in Section~\ref{sec:main} was
computed with exact rational arithmetic; it is not formalized and is not used in any proof.

\section*{Acknowledgments}
We thank Boris Alexeev for finding the first counterexample to the formula of Chung,
Erd\H{o}s and Graham, and Sean Eberhard for his high-precision computation of $\rho$.
We thank Haijiao Cai, Yong Su and Zhong Zhuang for helpful discussions, and the maintainers of the
Erd\H{o}s problems website and of the formal-conjectures project.

\appendix
\section{Notation}\label{app:notation}
The following table lists the notation in order of appearance. Local notation used only
inside one proof is omitted.

{\small
\renewcommand{\arraystretch}{1.15}
\begin{longtable}{@{}p{0.25\textwidth}p{0.55\textwidth}p{0.14\textwidth}@{}}
\toprule Symbol & Meaning & Defined in\\ \midrule \endhead
\bottomrule \endfoot
\multicolumn{3}{@{}l}{\emph{Staircases and the formula}}\\
$\mathrm{wt}(p)$ & weight $2^a3^b$ of the point $p=(a,b)$ & \S\ref{sec:reduction}\\
$D_t$, $D_n$ & staircase $\{p:\mathrm{wt}(p)\le t\}$; $n=\lfloor t\rfloor$ & \S\ref{sec:reduction}\\
$K(a,b)$ & corner $\{(a,b),(a+1,b),(a,b+1)\}$ & \S\ref{sec:reduction}\\
$\tau(t)$ & least size of a cover of $D_t$ & \S\ref{sec:reduction}\\
$\ell_b$, $h_a$ & length of row $b$, height of column $a$ & \S\ref{sec:board}\\
$d_b$ & drop $\ell_b-\ell_{b+1}$ & \S\ref{sec:board}\\
$121,122,212,221$ & head $(d_0,d_1,d_2)$ & Cor.~\ref{cor:heads}\\
A, B, C & vertical types of the first three columns & \eqref{eq:vshapes}\\
$\chi(p)$ & colour $(a+2b)\bmod 3$ & \S\ref{sec:board}\\
$P_c(n)$, $N_c(n)$ & set and number of points of colour $c$ & \S\ref{sec:board}\\
$\gamma_c(n)$ & correction, $0$ or $1$ & \eqref{eq:gamma}\\
$C_c(n)$ & candidate $N_c(n)-\gamma_c(n)$ & \S\ref{sec:board}\\
$g(n)$ & formula $\min_cC_c(n)$ & \eqref{eq:g}\\
$\sigma_c(n)$ & slack $C_c(n)-g(n)\ge0$ & \S\ref{sec:board}\\
$[c\equiv x]$ & $1$ if $c\equiv x\pmod3$, $0$ otherwise & \S\ref{sec:board}\\
\multicolumn{3}{@{}l}{\emph{Restrictions and cuts}}\\
$n_{x,y}$ & $\lfloor n/(2^x3^y)\rfloor$ & \S\ref{sec:tools}\\
$Q_{x,y}$ & quadrant $\{a\ge x,\ b\ge y\}$ & \S\ref{sec:tools}\\
$\pi_{x,y}$ & translation $(a,b)\mapsto(a+x,b+y)$ & \S\ref{sec:tools}\\
$R_{x,y}(Y)$ & restriction $\pi_{x,y}^{-1}(Y\cap Q_{x,y})$, a cover of $D_{n_{x,y}}$ & Lemma~\ref{lem:restrict}\\
$B_c(x,y)$ & contribution of the removed points to the candidate of colour $c$ & \S\ref{sec:diff}\\
$\Delta_{x,y}$ & $g(n)-g(n_{x,y})$ & \eqref{eq:cutDiff}\\
$\theta_b(c)$ & number of points of colour $c$ in row $b$ & \S\ref{sec:diff}\\
$P^0_c(n)$ & points of colour $c$ in row $0$ & Lemma~\ref{lem:bottom}\\
\multicolumn{3}{@{}l}{\emph{Strips and words}}\\
lane, layer & first and second coordinate of a strip & \S\ref{sec:strips}\\
$m$ & number of full layers; $m=\ell_2$ in \S\ref{sec:lower} & \S\ref{sec:strips}\\
$\eta$ & excess lengths of the lanes over $m$; determines the cap type & \S\ref{sec:strips}\\
A, B, C, H & cap types of a strip & \S\ref{sec:strips}\\
$o$ & offset of a cap type & table in \S\ref{sec:strips}\\
$A_i$ & mask $\{x:(x,i)\in Y\}$ of layer $i$ & \S\ref{sec:strips}\\
$\Lt,\Mt,\Rt$ & names of the lanes $0,1,2$; also the letters of words & \S\ref{sec:strips}\\
$\varphi(A)$ & $1$ if $A=\emptyset$, $0$ otherwise & \S\ref{sec:strips}\\
$\kappa$; $\kappa_0,\kappa_1$ & number of cap points; at equality, the cap points counted in lanes $0$, $1$ ($\kappa_0+\kappa_1=o$) & Lemma~\ref{lem:caps}, Prop.~\ref{prop:equality}\\
$\nu$, $w$ & normalized letter; word $\nu(A_0)\cdots\nu(A_{m-1})$ & \S\ref{sec:strips}\\
$\#_X(w)$ & number of letters $X$ & \S\ref{sec:strips}\\
$e_{XY}(w)$ & number of factors $XY$ & \S\ref{sec:strips}\\
$f_X(w)$, $\lambda_X(w)$ & indicators that $w$ begins, ends with $X$ & \S\ref{sec:strips}\\
$\beta^q$ & $(\Rt\Lt\Mt)^q$ & \S\ref{sec:strips}\\
$r,\alpha,v$ & number of blocks, of single letters $\Mt$, and the tail in the word lemma & Lemma~\ref{lem:blocks}\\
\multicolumn{3}{@{}l}{\emph{The induction step}}\\
failure & cover $Y$ with $\abs{Y}<g(n)$ & \S\ref{sec:lower}\\
$X_b$ & number of points of $Y$ in row $b$ & \eqref{eq:Xw}\\
$\xi_a$ & number of points of $Y$ in column $a$ & Prop.~\ref{prop:vertical}\\
$q,s$ & $m=3q+s$, $0\le s\le2$ & \S\ref{sec:212}\\
$q',s'$ & $k=3q'+s'$, where $h_0=k+1$ & Prop.~\ref{prop:vertical}\\
$z$ & the point $(m-4,4)$ in head $122$ & Lemma~\ref{lem:fourth}\\
\multicolumn{3}{@{}l}{\emph{The finite base}}\\
$W$ & number of columns $\ell_0$ & \S\ref{sec:base}\\
$Z_a$; $Z,Z'$ & mask of column $a$ of a cover; general column masks & \S\ref{sec:base}\\
$\Pi_a$, $\Lambda$ & certificate and the lower bound it gives & \S\ref{sec:base}\\
$\operatorname{req}(Z)$, $\Theta$ & auxiliary quantities in the compatibility check & \S\ref{sec:base}\\
\end{longtable}
}

\end{document}